\documentclass[11pt,reqno,a4paper]{amsart}
\usepackage{amsmath,amssymb,amsthm,mathrsfs,bm}
\usepackage[a4paper,margin=1in]{geometry}
\usepackage{xcolor}
\usepackage{hyperref}
\usepackage[nameinlink,capitalize,noabbrev]{cleveref}
\hypersetup{colorlinks=true,linkcolor=black,citecolor=black,urlcolor=black}

\numberwithin{equation}{section}
\theoremstyle{plain}
\newtheorem{thm}{Theorem}[section]
\newtheorem{prop}[thm]{Proposition}
\newtheorem{lemma}[thm]{Lemma}

\theoremstyle{definition}
\newtheorem{defi}[thm]{Definition}

\newtheorem{example}[thm]{Example}

\crefname{thm}{theorem}{theorems}
\Crefname{thm}{Theorem}{Theorems}
\crefname{prop}{proposition}{propositions}
\Crefname{prop}{Proposition}{Propositions}
\crefname{lemma}{lemma}{lemmas}
\Crefname{lemma}{Lemma}{Lemmas}
\crefname{conj}{conjecture}{conjectures}
\Crefname{conj}{Conjecture}{Conjectures}
\crefname{cor}{corollary}{corollaries}
\Crefname{cor}{Corollary}{Corollaries}
\crefname{defi}{definition}{definitions}
\Crefname{defi}{Definition}{Definitions}
\crefname{rmk}{remark}{remarks}
\Crefname{rmk}{Remark}{Remarks}
\crefname{example}{example}{examples}
\Crefname{example}{Example}{Examples}

\newcommand{\F}{\mathbb{F}}
\newcommand{\Z}{\mathbb{Z}}
\newcommand{\Q}{\mathbb{Q}}
\newcommand{\R}{\mathbb{R}}

\newcommand{\E}{\mathbb{E}}
\newcommand{\Y}{\mathbb{Y}}
\renewcommand{\P}{\mathbb{P}}

\DeclareMathOperator{\val}{val}
\DeclareMathOperator{\Mat}{Mat}
\DeclareMathOperator{\Hom}{Hom}
\DeclareMathOperator{\Sur}{Sur}
\DeclareMathOperator{\Ext}{Ext}
\DeclareMathOperator{\Cok}{Cok}
\DeclareMathOperator{\Aut}{Aut}
\DeclareMathOperator{\Res}{Res}
\DeclareMathOperator{\ord}{ord}
\DeclareMathOperator{\supp}{supp}
\renewcommand{\Re}{\operatorname{Re}}

\title[Universality thresholds for $p$-adic roots]{Universality thresholds for $p$-adic roots}
\author{Jiahe Shen}
\date{\today}
\begin{document}
\begin{abstract}
We study the sparsity thresholds for universality of local root statistics of random matrices and random polynomials over $\Z_p$. For random matrices with independent $\alpha_n$-balanced entries, we obtain weak universality at the sharp threshold $n\alpha_n-\log n\to+\infty$, together with a sharp-threshold strengthening of the polynomial cokernel universality theorem of Cheong-Yu \cite{cheongYu}. For convergence of expected $m$-tuple eigenvalue statistics, we establish the sufficient condition $n\alpha_n\ge(m+2)\log n$ for sufficiently large $n$. For random polynomials with independent $\alpha_n$-balanced coefficients, the sharp thresholds for weak convergence and convergence of expected $m$-tuple counts of unit roots are $n\alpha_n\to\infty$ and $n\alpha_n-m\log n\to+\infty$, respectively. The proofs build on the resultant distribution method introduced in the author's previous work \cite{resultant} and refine and generalize the Fourier analysis developed in the author's subsequent work \cite{rational} on the sharp threshold for universality of rational canonical forms over finite fields.
\end{abstract}

\thanks{The author thanks Roger Van Peski for providing helpful comments. The author acknowledges support from Ivan Corwin's NSF grant DMS-2246576 and Simons Investigator grant 929852.}

\maketitle



\bigskip
\tableofcontents
\newpage

\section{Introduction}\label{sec:introduction}

In this paper, we study the sharp sparsity thresholds for the universality of root statistics of random matrices and random polynomials over $\Z_p$, both in terms of weak convergence and convergence of expectations. Our approach combines the resultant distribution method developed in the author's previous work \cite{resultant} with refined Fourier analysis.

Universality of eigenvalue statistics is a central theme in classical random matrix theory. In particular, the local eigenvalue statistics of Wigner matrices have been shown to exhibit universal behavior depending only on the symmetry class of the ensemble under rather general assumptions on the entry distributions; see, for example, Tao-Vu \cite{taoVuUniversality} and Erdős-Yau \cite{erdosYauUniversality}. A natural direction in the study of universality is to understand how sparse the matrix entries can be while preserving such universal behavior. Huang-Landon-Yau \cite{huangLandonYau} established bulk universality for sparse random matrices. For non-Hermitian random matrices with independent Bernoulli$(q_n)$ entries, Rudelson-Tikhomirov \cite{rudelsonTikhomirov} established the circular law under the optimal condition $nq_n\to\infty$. In a related direction, Basak-Rudelson \cite{basakRudelson} established the sharp threshold $nq_n-\log n\to+\infty$ for the invertibility of adjacency matrices of sparse random graphs. These results naturally motivate the study of sharp sparsity thresholds for eigenvalue statistics in the non-archimedean setting.

In the non-archimedean setting, the study of universality of root statistics is relatively recent. In previous work of Van Peski and the author \cite{shenVanPeski}, we studied the eigenvalue correlation functions of additive Haar random matrices over arbitrary finite extensions of $\Q_p$. For random polynomials with independent additive Haar coefficients, the corresponding root correlation functions were obtained by Caruso \cite{caruso}. Building on these works, the author introduced the resultant distribution method in \cite{resultant} and established universality of root statistics in both settings under a fixed non-concentration assumption. It is therefore natural to ask how far this assumption can be relaxed as the matrix size or polynomial degree tends to infinity. In addressing this question, we distinguish between weak convergence of root statistics and convergence of their expectations, as the latter is more sensitive to rare events.

\subsection{The random matrix setting}\label{subsec:intro-matrix}
Fix a prime $p$. We first recall the non-concentration condition used throughout the paper.
\begin{defi}\label[defi]{def:balanced}
For $0<\alpha\le 1-1/p$, a random variable $\xi\in\Z_p$ is said to be $\alpha$-balanced if $\P(\xi\equiv a\pmod p)\le 1-\alpha$ for every $a\in\F_p$.
\end{defi}
For each $n$, let $A_n\in\Mat_n(\Z_p)$ have independent $\alpha_n$-balanced entries, which need not be identically distributed. Here we allow $\alpha_n$ to tend to zero as $n\to\infty$. Write $P_{A_n}(x)=\det(xI_n-A_n)$ for its characteristic polynomial, and let $A_n^{\mathrm{Haar}}$ denote an additive Haar random matrix of the same size.

Let $K_1,\ldots,K_m$ be finite extensions of $\Q_p$ in a fixed algebraic closure. As in \cite{resultant}, write $\mathcal O_{K_i}$ for the ring of integers of $K_i$ and put
$$
\mathcal O_{K_i}^{\mathrm{new}}:=\{x\in\mathcal O_{K_i}:\Q_p[x]=K_i\}.
$$
For a nonzero polynomial $P\in\Z_p[x]$ and a clopen subset $U\subseteq\mathcal O_{K_1}^{\mathrm{new}}\times\cdots\times\mathcal O_{K_m}^{\mathrm{new}}$ (in the relative topology), denote by $Z_U(P)$ the number of ordered tuples $(x_1,\ldots,x_m)\in U$ such that $P(x_i)=0$ for every $i$ and the $x_i$ lie in pairwise distinct Galois orbits over $\Q_p$. We set $Z_U(0)=0$. In particular, $Z_U(P)$ counts distinct roots rather than roots with multiplicity. By the Haar convergence results recalled in \Cref{prop:haar-limits}, $Z_U(P_{A_n^{\mathrm{Haar}}})$ converges in distribution to a random variable which we denote by $Z_U^{\mathrm{Haar}}$. Our first theorem identifies the sharp sparsity threshold for weak universality over all independent $\alpha_n$-balanced ensembles. To the best of our knowledge, this is the first sharp sparsity threshold for weak universality of eigenvalue statistics of $p$-adic random matrices.
\begin{thm}[Weak universality for random matrices]\label{thm:matrix-weak}
Let $K_1,\ldots,K_m$ and $U$ be as above. If
$$
n\alpha_n-\log n\longrightarrow+\infty,
$$
then $Z_U(P_{A_n})\overset{d}{\longrightarrow}Z_U^{\mathrm{Haar}}$.
\end{thm}
For convergence of expectations, we obtain a sufficient condition which is not known to be sharp. We expect that the sharp threshold is again $n\alpha_n-\log n\to+\infty$, but the moment estimates available in the present paper require a larger constant in front of $\log n$. In previous work of Van Peski and the author \cite[Theorem~6.2]{shenVanPeski}, we obtained the limiting Haar eigenvalue correlation function $\rho_{K_1,\ldots,K_m}^{(\infty)}$ on $\mathcal O_{K_1}^{\mathrm{new}}\times\cdots\times\mathcal O_{K_m}^{\mathrm{new}}$.
\begin{thm}[Expectation universality for random matrices]\label{thm:matrix-expectation}
Let $K_1,\ldots,K_m$ and $U$ be as above. If
$$
n\alpha_n\ge(m+2)\log n
$$
for sufficiently large $n$, then
$$
\lim_{n\to\infty}\E[Z_U(P_{A_n})]=\E[Z_U^{\mathrm{Haar}}]=\int_U\rho_{K_1,\ldots,K_m}^{(\infty)}(x_1,\ldots,x_m)\,dx_1\cdots dx_m,
$$
where $dx_i$ denotes additive Haar probability measure on $\mathcal O_{K_i}$.
\end{thm}
Combining \Cref{thm:matrix-expectation} with the explicit limiting Haar eigenvalue correlation formulas yields explicit limiting expected counts of eigenvalues and eigenvalue tuples, as in the author's previous work \cite[Corollaries~1.3 and~1.4]{resultant}. We do not repeat these formulas here.

The main algebraic input for \Cref{thm:matrix-weak} is the following theorem, which strengthens the polynomial cokernel universality theorem of Cheong-Yu \cite[Theorem~1.3]{cheongYu} by establishing the sharp sparsity threshold. For a monic nonconstant polynomial $Z\in\Z_p[x]$, the quotient $\Cok(Z(A_n))=\Z_p^n/Z(A_n)\Z_p^n$ is naturally a module over $\Z_p[x]/(Z)$, where $x$ acts by $A_n$.
\begin{thm}[Polynomial cokernel universality]\label{thm:cheong-yu}
Suppose that $n\alpha_n-\log n\to+\infty$. Fix a monic nonconstant polynomial $Z\in\Z_p[x]$, and write $\overline Z=\prod_{i=1}^r F_i^{e_i}$ for its reduction modulo $p$, where the $F_i$ are distinct monic irreducible polynomials and $d_i=\deg F_i$. Put $R=\Z_p[x]/(Z)$ and regard $\F_{p^{d_i}}=\F_p[x]/(F_i)$ as an $R$-module. Then, for every finite $R$-module $G$,
\begin{align*}
\begin{split}
\lim_{n\to\infty}\P(\Cok(Z(A_n))\simeq_R G)
&=\frac{1}{|\Aut_R(G)|}\prod_{i=1}^r\prod_{j=1}^{\infty}\left(1-\frac{|\Ext_R^1(G,\F_{p^{d_i}})|}{|\Hom_R(G,\F_{p^{d_i}})|}p^{-jd_i}\right).
\end{split}
\end{align*}
\end{thm}

The limiting distribution in \Cref{thm:cheong-yu} is the same probability distribution as in the additive Haar case. The following example shows the sharpness of the conditions in \Cref{thm:matrix-weak,thm:cheong-yu} in general and explains why the condition $n\alpha_n-\log n\to+\infty$ is also necessary for expectation universality in general.
\begin{example}[Bernoulli random matrices]\label[example]{ex:matrix}
Let $A_n$ have independent Bernoulli$(\alpha_n)$ entries, where $\alpha_n\le 1/2$. If $n\alpha_n=\log n+c$ for some $c\in\R$, then the number of zero rows of $A_n$ converges in distribution to $\operatorname{Pois}(e^{-c})$. In particular,
$$
\liminf_{n\to\infty}\P(0\text{ is an eigenvalue of }A_n)\ge 1-\exp(-e^{-c})>0.
$$
On the other hand, taking $m=1$, $K_1=\Q_p$ and $U=p^k\Z_p$, the limiting Haar statistic satisfies $\E[Z_U^{\mathrm{Haar}}]\to 0$ as $k\to\infty$ by \Cref{thm:haar-correlation} and the integrability of the limiting one-point correlation function on $\Z_p$. Since $\P(Z_U^{\mathrm{Haar}}\ge 1)\le\E[Z_U^{\mathrm{Haar}}]$, taking $k$ sufficiently large rules out weak universality and expectation universality. The same zero-row event also makes $\Cok(A_n)$ infinite, giving sharpness of \Cref{thm:cheong-yu} with $Z(x)=x$.
\end{example}

The proof of \Cref{thm:cheong-yu} relies on the surjection moment method of Sawin-Wood \cite[Theorem~1.6]{sawinWood} and a generalization of the Fourier analysis developed by the author in \cite{rational}, which refined the sharp threshold result of Lee \cite{lee} for cokernel universality over finite fields. We then combine these results with the resultant distribution method developed by the author in \cite[Section 3]{resultant} to establish universality of eigenvalue statistics. 

\subsection{The random polynomial setting}\label{subsec:intro-poly}
Universality of root statistics has also been extensively studied in the classical theory of random polynomials. For random polynomials with i.i.d.\ nondegenerate complex coefficients, Ibragimov-Zaporozhets \cite{ibragimovZaporozhets} showed that the empirical distribution of the roots converges almost surely to the uniform measure on the unit circle if and only if the coefficient distribution has a finite logarithmic moment. Dauvergne \cite{dauvergne} extended this result to random linear combinations of orthogonal polynomials and obtained sharp conditions for convergence in probability as well as almost sure convergence. At the local level, Tao-Vu \cite{taoVuPolynomial} established universality of root correlation functions for several classes of random polynomials.

In the $p$-adic setting, universality of root statistics under a fixed non-concentration assumption was established by the author in \cite[Theorem~1.6]{resultant}. Analogously to the random matrix setting, we aim to determine the sharp sparsity thresholds for this universality phenomenon. Consider random polynomials
$$
P_n(x)=\sum_{j=0}^n\xi_{n,j}x^j,
$$
where the coefficients $\xi_{n,j}$ are independent and $\alpha_n$-balanced. As in \cite{resultant}, we restrict our attention to roots of absolute value one, since the statistics of roots outside the unit locus need not be universal. Let $P_n^{\mathrm{Haar}}$ be the corresponding random polynomial with independent additive Haar coefficients. For a clopen subset $U\subseteq\mathcal O_{K_1}^{\mathrm{new}}\times\cdots\times\mathcal O_{K_m}^{\mathrm{new}}$ contained in $\mathcal O_{K_1}^{\times}\times\cdots\times\mathcal O_{K_m}^{\times}$, denote the weak limit of $Z_U(P_n^{\mathrm{Haar}})$ by $Z_U^{\mathrm{Haar},\mathrm{poly}}$, whose existence follows from \Cref{prop:haar-limits}. The following theorem identifies the sharp sparsity threshold for weak universality of root statistics at every fixed order $m\ge1$.
\begin{thm}[Weak universality for random polynomials]\label{thm:poly-weak}
Let $K_1,\ldots,K_m$ and $U$ be as above. If
$$
n\alpha_n\longrightarrow\infty,
$$
then $Z_U(P_n)\overset{d}{\longrightarrow} Z_U^{\mathrm{Haar},\mathrm{poly}}$. 
\end{thm}
For the Haar polynomial model, Caruso \cite[Theorem~5.8]{caruso} obtained the correlation function $\rho_{K_1,\ldots,K_m}^{(\infty),\mathrm{poly}}$, which stabilizes once the polynomial degree parameter $n$ is at least $2\sum_{i=1}^m[K_i:\Q_p]-1$. In contrast to the random matrix setting, we also establish the sharp sparsity threshold for expectation universality at every fixed order $m\ge1$.
\begin{thm}[Expectation universality for random polynomials]\label{thm:poly-expectation}
Fix $m\ge 1$. Let $K_1,\ldots,K_m$ and $U$ be as above. If
$$
n\alpha_n-m\log n\longrightarrow+\infty,
$$
then
$$
\lim_{n\to\infty}\E[Z_U(P_n)]=\E[Z_U^{\mathrm{Haar},\mathrm{poly}}]=\int_U\rho_{K_1,\ldots,K_m}^{(\infty),\mathrm{poly}}(x_1,\ldots,x_m)\,dx_1\cdots dx_m.
$$
\end{thm}
In particular, expectation universality simultaneously at every fixed order holds uniformly precisely when $n\alpha_n/\log n\to\infty$. The distinction between the thresholds in \Cref{thm:poly-weak,thm:poly-expectation} comes from the possibility of a rare event producing a polynomial with $n$ distinct unit roots. The sharpness of both thresholds, for every fixed $m\ge1$, is established by the explicit example in \Cref{ex:poly}.

\subsection{Outline of the paper}
The remainder of the paper is organized as follows.

In \Cref{sec:preliminaries}, we recall the limiting root correlation functions for the two Haar models and review the resultant distribution method, with particular emphasis on the distinction between degree tightness and moment tightness. We also collect the Fourier estimates used throughout the paper.

\Cref{sec:matrix} is devoted to the random matrix setting. We first establish the sharp sparsity threshold for polynomial cokernel universality in \Cref{thm:cheong-yu}, which, combined with the resultant distribution method, yields \Cref{thm:matrix-weak}. We then develop additional surjection moment estimates to establish moment tightness and prove \Cref{thm:matrix-expectation}.

Finally, in \Cref{sec:polynomial}, we study random polynomials with independent coefficients. We use Fourier analysis to study their distributions in quotient rings and obtain the divisibility estimates needed for the proofs of \Cref{thm:poly-weak,thm:poly-expectation}. We conclude with an explicit example demonstrating the sharpness of both sparsity thresholds.

\subsection{AI statement}

The research questions studied in this paper were formulated by the author. For weak universality in both the random matrix and random polynomial settings, as well as expectation universality in the random polynomial setting, the author derived the arguments independently and used ChatGPT primarily to carry out routine calculations and work out technical details. In the case of expectation universality for random matrices, the sufficient condition stated in \Cref{thm:matrix-expectation}, together with the proof establishing this condition, was obtained by ChatGPT through a series of interactions with the author. The author subsequently worked through the proof in detail, checked its mathematical arguments, and revised its exposition.

ChatGPT was also used extensively in the writing of the entire manuscript. For each part of the paper, the author first worked with ChatGPT through multiple rounds of drafting and revision, then rewrote the resulting text himself, and finally used ChatGPT for another round of proofreading and consistency checks. The author also used ChatGPT to generate referee-style reports on earlier drafts, critically evaluated these reports, and selectively incorporated their suggestions. The author has checked the mathematical arguments and the final manuscript and takes full responsibility for the content of this paper.

\section{Preliminaries}\label{sec:preliminaries}

In this section, we introduce the notation used throughout the paper, recall the limiting root correlation functions for Haar random matrices and random polynomials, and review the resultant distribution method developed in the author's previous work \cite{resultant}. In particular, we explain how weak convergence and convergence of expectations of root statistics can be reduced to convergence of resultant distributions and appropriate tightness conditions on the degrees of distinguished factors. We also collect the Fourier estimates used in both the random matrix and random polynomial settings.

To begin with, let $\Y$ denote the set of integer partitions, including the zero partition, i.e.,
$$
\Y:=\{\lambda=(\lambda_1,\lambda_2,\ldots):\lambda_1\ge\lambda_2\ge\cdots\ge0,\ \lambda_i\in\Z,\ \lambda_i=0\text{ for all but finitely many }i\}.
$$
The positive integers $\lambda_i$ are called the parts of $\lambda$. We write $|\lambda|:=\sum_{i\ge1}\lambda_i$ for the size of $\lambda$, $\ell(\lambda):=\#\{i\ge1:\lambda_i>0\}$ for its length, and $\lambda_1$ for its largest part.

\subsection{Haar models and root correlations}\label{subsec:haar-correlations}

Throughout the paper, we fix a prime $p$ and an algebraic closure $\overline{\Q_p}$ of $\Q_p$. All finite extensions of $\Q_p$ are viewed as subfields of $\overline{\Q_p}$. We write $\val$ for the extension of the $p$-adic valuation to $\overline{\Q_p}$, normalized by $\val(p)=1$, and put $\lVert x\rVert=p^{-\val(x)}$, with $\val(0)=\infty$.

For a finite extension $K/\Q_p$, let $\mathcal O_K$ denote its ring of integers and $\mathcal O_K^\times$ its group of units. We write
$$
K^{\mathrm{new}}:=\{x\in K:\Q_p[x]=K\},
$$
and define
$$
\mathcal O_K^{\mathrm{new}}:=K^{\mathrm{new}}\cap\mathcal O_K,\qquad
\mathcal O_K^{\times,\mathrm{new}}:=K^{\mathrm{new}}\cap\mathcal O_K^\times.
$$
Let $\mu_K$ denote the additive Haar probability measure on $\mathcal O_K$. If $\pi_K$ is a uniformizer of $K$ and $q_K$ is the cardinality of its residue field, then
$$
\mu_K(a+\pi_K^r\mathcal O_K)=q_K^{-r}
$$
for every $a\in\mathcal O_K$ and $r\geq 0$. Since
$$
\mathcal O_K\setminus\mathcal O_K^{\mathrm{new}}
=\bigcup_{\Q_p\subseteq L\subsetneq K}\mathcal O_L
$$
is contained in a finite union of proper $\Q_p$-linear subspaces of $K$, we have $\mu_K(\mathcal O_K^{\mathrm{new}})=1$.

For finite extensions $K_1,\ldots,K_m$ of $\Q_p$, all integrals over subsets of $\mathcal O_{K_1}\times\cdots\times\mathcal O_{K_m}$ are taken with respect to the product Haar probability measure $\mu_{K_1}\otimes\cdots\otimes\mu_{K_m}$. In particular, we use $dx_1\cdots dx_m$ to denote this product measure.

Recall that, for a nonzero polynomial $P\in\Z_p[x]$ and a subset
$$
U\subseteq\mathcal O_{K_1}^{\mathrm{new}}\times\cdots\times\mathcal O_{K_m}^{\mathrm{new}},
$$
the statistic $Z_U(P)$ counts ordered tuples $(x_1,\ldots,x_m)\in U$ of roots of $P$ belonging to pairwise distinct Galois orbits over $\Q_p$. The restriction to $\mathcal O_{K_i}^{\mathrm{new}}$ allows us to keep track of the finite extension generated by each root, in addition to its location.

We now recall the eigenvalue correlation functions for additive Haar random matrices developed in previous work of Van Peski and the author \cite{shenVanPeski}. Let $A_n^{\mathrm{Haar}}\in\Mat_n(\Z_p)$ be a random matrix whose entries are independent and additive Haar distributed on $\Z_p$, and let
$$
P_{A_n^{\mathrm{Haar}}}(x):=\det(xI_n-A_n^{\mathrm{Haar}})
$$
be its characteristic polynomial.

In \cite{shenVanPeski}, we studied the joint eigenvalue statistics of $A_n^{\mathrm{Haar}}$ over arbitrary finite extensions of $\Q_p$, both at finite matrix size and in the limit as $n\to\infty$. The following result gives the limiting correlation functions that appear in the main theorems of the present paper.

\begin{thm}[Limiting eigenvalue correlations for Haar random matrices]\label{thm:haar-correlation}
Let $K_1,\ldots,K_m$ be finite extensions of $\Q_p$. There exists a nonnegative function
$$
\rho_{K_1,\ldots,K_m}^{(\infty)}:
\mathcal O_{K_1}^{\mathrm{new}}\times\cdots\times\mathcal O_{K_m}^{\mathrm{new}}
\longrightarrow\R_{\geq 0}
$$
such that, for every measurable subset
$$
U\subseteq\mathcal O_{K_1}^{\mathrm{new}}\times\cdots\times\mathcal O_{K_m}^{\mathrm{new}},
$$
we have
$$
\lim_{n\to\infty}\E[Z_U(P_{A_n^{\mathrm{Haar}}})]
=\int_U\rho_{K_1,\ldots,K_m}^{(\infty)}(x_1,\ldots,x_m)\,dx_1\cdots dx_m.
$$
\end{thm}

\begin{proof}
This follows from \cite[Theorem~6.2]{shenVanPeski}; see also \cite[Theorem~2.1]{resultant}. We briefly explain the correspondence between the two sets of notation. In \cite{shenVanPeski}, the product of finite extensions
$$
E:=K_1\times\cdots\times K_m
$$
is used to parametrize the joint eigenvalue statistics, and the corresponding limiting correlation function is denoted by $\rho_E^{(\infty)}$. Thus, in our notation,
$$
\rho_{K_1,\ldots,K_m}^{(\infty)}=\rho_E^{(\infty)}.
$$
Moreover, the random variable $Z_{U,n}$ in \cite[Theorem~6.2]{shenVanPeski} agrees with $Z_U(P_{A_n^{\mathrm{Haar}}})$, since the eigenvalues of $A_n^{\mathrm{Haar}}$ are precisely the roots of its characteristic polynomial and both statistics impose the same condition on Galois orbits. The normalization of Haar measure also agrees with our convention above. The desired identity therefore follows from \cite[Theorem~6.2]{shenVanPeski}.
\end{proof}

For random polynomials, the analogous reference model is given by
$$
P_n^{\mathrm{Haar}}(x)=\eta_nx^n+\cdots+\eta_1x+\eta_0,
$$
where $\eta_0,\ldots,\eta_n$ are independent and additive Haar distributed on $\Z_p$. The joint root correlation functions for this model were obtained by Caruso \cite[Theorem~5.8]{caruso}. More precisely, writing $E=K_1\times\cdots\times K_m$ and $r=\sum_{i=1}^m[K_i:\Q_p]$, Caruso's correlation function $\rho_{E,n}$ satisfies
$$
\E[Z_U(P_n^{\mathrm{Haar}})]
=\int_U\rho_{E,n}(x_1,\ldots,x_m)\,dx_1\cdots dx_m,
$$
and is independent of $n$ once $n\geq 2r-1$. Following \cite{resultant}, we denote the stabilized correlation function by
$$
\rho_{K_1,\ldots,K_m}^{(\infty),\mathrm{poly}}
:=\rho_{E,n},\qquad n\geq 2r-1.
$$
In particular, for every measurable subset
$$
U\subseteq\mathcal O_{K_1}^{\mathrm{new}}\times\cdots\times\mathcal O_{K_m}^{\mathrm{new}},
$$
we have
$$
\lim_{n\to\infty}\E[Z_U(P_n^{\mathrm{Haar}})]
=\int_U\rho_{K_1,\ldots,K_m}^{(\infty),\mathrm{poly}}(x_1,\ldots,x_m)\,dx_1\cdots dx_m.
$$
As explained in the introduction, in the universality problem for random polynomials we restrict our attention to subsets of $\mathcal O_{K_1}^{\times,\mathrm{new}}\times\cdots\times\mathcal O_{K_m}^{\times,\mathrm{new}}$.

\subsection{The resultant distribution method}\label{subsec:resultant-method}

We now recall the framework of the resultant distribution method developed in \cite{resultant}. The main idea is to recover the limiting distribution of a random polynomial, and hence its limiting root statistics, from the distributions of its resultant valuations against fixed test polynomials.

Throughout the paper, let $F_1=x,F_2,F_3,\ldots$ be an enumeration of all monic irreducible polynomials over $\F_p$, and write $d_i:=\deg F_i$. We denote by $\overline{\Z_p}$ the ring of algebraic integers in $\overline{\Q_p}$. For each $i\geq 1$, let $\mathcal U_i$ be the subset of $\overline{\Z_p}$ consisting of those elements whose minimal polynomial over $\Q_p$ reduces modulo $p$ to a power of $F_i$. We refer to $\mathcal U_i$ as the lifted subspace associated with $F_i$. Thus
$$
\overline{\Z_p}=\bigsqcup_{i\geq 1}\mathcal U_i.
$$
In particular, since $F_1=x$, we have
$$
\mathcal U_1=\{x\in\overline{\Q_p}:\lVert x\rVert<1\},
$$
and $\bigsqcup_{i\geq 2}\mathcal U_i$ consists of all elements of $\overline{\Z_p}$ of absolute value one.

Fix a finite set $S\subseteq\Z_{>0}$. Let $\mathscr P^S$ denote the space of monic polynomials over $\Z_p$ whose roots all lie in $\bigcup_{i\in S}\mathcal U_i$. For each $d\geq 0$, let $\mathscr P_d^S$ be the subset of $\mathscr P^S$ consisting of polynomials of degree $d$. We equip
$$
\mathscr P^S=\bigsqcup_{d\geq 0}\mathscr P_d^S
$$
with the disjoint-union topology, where each $\mathscr P_d^S$ is equipped with the coefficient topology inherited from $\Z_p^d$.

For a polynomial $P\in\Z_p[x]$ with nonzero reduction $\overline P$ modulo $p$, write
$$
\overline P=c\prod_{i\geq 1}F_i^{\ord_{F_i}(\overline P)}
$$
with $c\in\F_p^\times$. By Hensel's lemma, there exists a unique monic factor $P^S$ of $P$ satisfying
$$
\overline{P^S}=\prod_{i\in S}F_i^{\ord_{F_i}(\overline P)}.
$$
We refer to $P^S$ as the $S$-distinguished factor of $P$. In particular, $P^S\in\mathscr P^S$ and
\begin{equation}\label{eq:distinguished-degree}
\deg P^S=\sum_{i\in S}d_i\ord_{F_i}(\overline P).
\end{equation}
When $\overline P=0$, we adopt the convention $P^S=1$. The contribution of this exceptional case will be treated separately in the random polynomial setting.

For any finite extension $K/\Q_p$, there exists a finite set $S\subseteq\Z_{>0}$ such that $\mathcal O_K\subseteq\bigcup_{i\in S}\mathcal U_i$. This follows from the finiteness of the residue field of $K$. Hence, given finite extensions $K_1,\ldots,K_m$ of $\Q_p$, we may choose a finite set $S\subseteq\Z_{>0}$ such that
$$
\mathcal O_{K_j}^{\mathrm{new}}\subseteq\bigcup_{i\in S}\mathcal U_i,\qquad 1\leq j\leq m.
$$
For the random polynomial setting, we instead choose a finite set $S\subseteq\Z_{>0}\setminus\{1\}$ such that
$$
\mathcal O_{K_j}^{\times,\mathrm{new}}\subseteq\bigcup_{i\in S}\mathcal U_i,\qquad 1\leq j\leq m.
$$
With either choice of $S$, for the corresponding subsets $U$ considered in our main theorems, we have
\begin{equation}\label{eq:root-count-distinguished}
Z_U(P)=Z_U(P^S)
\end{equation}
whenever $\overline P\neq 0$.

We next recall the properties of the resultant that will be used throughout the paper. For two nonzero polynomials
$$
Z_1(x)=a\prod_{i=1}^{r_1}(x-x_i),\qquad
Z_2(x)=b\prod_{j=1}^{r_2}(x-y_j)
$$
in $\Z_p[x]$, their resultant is given by
$$
\Res(Z_1,Z_2)=a^{r_2}b^{r_1}\prod_{i=1}^{r_1}\prod_{j=1}^{r_2}(x_i-y_j).
$$
The resultant belongs to $\Z_p$ and vanishes precisely when the two polynomials have a common root. We use the convention $\Res(Z,1)=\Res(1,Z)=1$, and $\Res(Z,0)=\Res(0,Z)=0$ for nonconstant $Z$.

If $Z_1$ is monic, the quotient $\Z_p[x]/(Z_1)$ is a finite free $\Z_p$-module, and the resultant admits the following linear-algebraic interpretation:
\begin{equation}\label{eq:resultant-multiplication}
\Res(Z_1,Z_2)=\det\left(m_{Z_2}:\Z_p[x]/(Z_1)\longrightarrow\Z_p[x]/(Z_1)\right),
\end{equation}
where $m_{Z_2}$ denotes multiplication by $Z_2$.

Recall also that the resultant is multiplicative in both arguments and satisfies
$$
\Res(Z_1,Z_2)=(-1)^{\deg Z_1\deg Z_2}\Res(Z_2,Z_1).
$$
In particular, if at least one of $Z_1,Z_2$ is monic and their reductions modulo $p$ are relatively prime, then $\val(\Res(Z_1,Z_2))=0$; see \cite[Propositions~2.3 and 2.4]{resultant}.

For a polynomial $P\in\Z_p[x]$ with $\overline P\neq 0$ and a test polynomial $Z\in\mathscr P^S$, we have
$$
\val(\Res(P,Z))=\val(\Res(P^S,Z))+\val(\Res(P/P^S,Z)).
$$
By the definition of $P^S$, the reductions of $P/P^S$ and $Z$ are relatively prime. Consequently,
\begin{equation}\label{eq:resultant-distinguished}
\val(\Res(P,Z))=\val(\Res(P^S,Z)).
\end{equation}
Together with \eqref{eq:root-count-distinguished}, this identity allows us to restrict both the resultant distributions and the root statistics to finitely many lifted subspaces.

We now state the main results of the resultant distribution method in the form needed in the present paper. The following theorem combines \cite[Theorems~3.1--3.3]{resultant}.

\begin{thm}[The resultant distribution method]\label{thm:resultant-method}
Fix a finite set $S\subseteq\Z_{>0}$.
\begin{enumerate}
\item \textup{(Determination by resultant distributions).} Let $P_1^S$ and $P_2^S$ be random elements of $\mathscr P^S$. Suppose that, for every fixed $Z\in\mathscr P^S$,
$$
\val(\Res(P_1^S,Z))\overset{d}{=}\val(\Res(P_2^S,Z)).
$$
Then $P_1^S\overset{d}{=}P_2^S$ as random elements of $\mathscr P^S$.

\item \textup{(Weak convergence from resultant distributions).} Let $P_1^S,P_2^S,\ldots$ be random elements of $\mathscr P^S$. Suppose that, for every fixed $Z\in\mathscr P^S$, the sequence
$$
\val(\Res(P_n^S,Z)),\qquad n\geq 1,
$$
converges weakly in $\Z_{\geq 0}\cup\{\infty\}$, equipped with the one-point compactification topology. Suppose further that the degrees $\deg P_n^S$ are tight, namely,
$$
\lim_{D\to\infty}\sup_{n\geq 1}\P(\deg P_n^S>D)=0.
$$
Then there exists a random element $P_\infty^S\in\mathscr P^S$, unique in distribution, such that
$$
P_n^S\overset{d}{\longrightarrow}P_\infty^S,\qquad n\to\infty.
$$
Furthermore, for every fixed $Z\in\mathscr P^S$,
$$
\val(\Res(P_n^S,Z))\overset{d}{\longrightarrow}
\val(\Res(P_\infty^S,Z)).
$$

\item \textup{(Convergence of root statistics and their expectations).} Assume the hypotheses of the previous item and let $P_\infty^S$ be the resulting limiting random polynomial. Let $K_1,\ldots,K_m$ be finite extensions of $\Q_p$, and let
$$
U\subseteq\mathcal O_{K_1}^{\mathrm{new}}\times\cdots\times\mathcal O_{K_m}^{\mathrm{new}}
$$
be clopen. If $P_\infty^S$ is almost surely squarefree, then
$$
Z_U(P_n^S)\overset{d}{\longrightarrow}Z_U(P_\infty^S).
$$
If, in addition,
$$
\lim_{D\to\infty}\sup_{n\geq 1}\E\left[
(\deg P_n^S)^m\mathbf 1_{\{\deg P_n^S>D\}}
\right]=0,
$$
then
$$
\lim_{n\to\infty}\E[Z_U(P_n^S)]
=\E[Z_U(P_\infty^S)].
$$
\end{enumerate}
\end{thm}

The distinction between the second and third parts of \Cref{thm:resultant-method} is particularly important for the present paper. To establish weak convergence of root statistics, it suffices to prove convergence of the resultant distributions and tightness of the distinguished degrees, provided that the limiting polynomial is almost surely squarefree. To establish convergence of expectations, however, we need the stronger degree condition in the third part of the theorem, which we refer to as moment tightness. This additional condition controls the contribution of rare polynomials having many roots in the prescribed lifted subspaces.

Finally, we record the convergence and squarefreeness properties of the limiting distinguished factors in the two Haar reference models.

\begin{prop}[Limiting Haar distinguished factors]\label[prop]{prop:haar-limits}
The following assertions hold.
\begin{enumerate}
\item For every finite set $S\subseteq\Z_{>0}$, there exists a random polynomial $Q_\infty^{\mathrm{Haar},S}\in\mathscr P^S$ such that
$$
P_{A_n^{\mathrm{Haar}}}^S\overset{d}{\longrightarrow}Q_\infty^{\mathrm{Haar},S}.
$$
Moreover, $Q_\infty^{\mathrm{Haar},S}$ is almost surely squarefree, and for every integer $m\geq 1$,
$$
\lim_{D\to\infty}\sup_{n\geq 1}\E\left[
(\deg P_{A_n^{\mathrm{Haar}}}^S)^m
\mathbf 1_{\{\deg P_{A_n^{\mathrm{Haar}}}^S>D\}}
\right]=0.
$$

\item For every finite set $S\subseteq\Z_{>0}\setminus\{1\}$, there exists a random polynomial $P_\infty^{\mathrm{Haar},S}\in\mathscr P^S$ such that
$$
P_n^{\mathrm{Haar},S}\overset{d}{\longrightarrow}P_\infty^{\mathrm{Haar},S},
$$
where $P_n^{\mathrm{Haar},S}$ denotes the $S$-distinguished factor of $P_n^{\mathrm{Haar}}$. Moreover, $P_\infty^{\mathrm{Haar},S}$ is almost surely squarefree, and for every integer $m\geq 1$,
$$
\lim_{D\to\infty}\sup_{n\geq 1}\E\left[
(\deg P_n^{\mathrm{Haar},S})^m
\mathbf 1_{\{\deg P_n^{\mathrm{Haar},S}>D\}}
\right]=0.
$$
\end{enumerate}
\end{prop}

\begin{proof}
The first assertion follows from \cite[Proposition~4.3 and Lemma~4.4]{resultant}. The second assertion follows from \cite[Proposition~6.3 and the proof of Theorem~1.6]{resultant}.
\end{proof}

Combining \Cref{thm:resultant-method} and \Cref{prop:haar-limits} with \Cref{thm:haar-correlation}, for the corresponding choices of $S$ and $U$, we obtain
$$
Z_U^{\mathrm{Haar}}\overset{d}{=}Z_U(Q_\infty^{\mathrm{Haar},S})
$$
and
$$
Z_U^{\mathrm{Haar},\mathrm{poly}}\overset{d}{=}Z_U(P_\infty^{\mathrm{Haar},S}).
$$
Their expectations are given by
\begin{align*}
\E[Z_U^{\mathrm{Haar}}]&=\int_U\rho_{K_1,\ldots,K_m}^{(\infty)}(x_1,\ldots,x_m)\,dx_1\cdots dx_m,\\
\E[Z_U^{\mathrm{Haar},\mathrm{poly}}]&=\int_U\rho_{K_1,\ldots,K_m}^{(\infty),\mathrm{poly}}(x_1,\ldots,x_m)\,dx_1\cdots dx_m.
\end{align*}
In the random polynomial setting, the exceptional event $\overline{P_n^{\mathrm{Haar}}}=0$ does not affect either of these convergence statements, since its probability is $p^{-(n+1)}$ and $Z_U(P_n^{\mathrm{Haar}})\leq n^m$.

\subsection{Fourier estimates}\label{subsec:fourier-estimates}
We collect the Fourier estimates for $\alpha$-balanced random variables that will be used in the proofs of our main theorems. A bound for each individual nontrivial character suffices for some of the arguments. To obtain the sharp thresholds, however, we need to average the Fourier factors using character orthogonality.

We first recall the standard bound for a single nontrivial character due to Wood \cite[Lemma~2.2]{woodCL}, in the form needed here.
\begin{lemma}[Single-character damping]\label[lemma]{lem:character-damping}
Let $\xi$ be an $\alpha$-balanced random variable in $\Z_p$. For every $a\ge1$ and every nontrivial additive character $\chi$ of $\Z/p^a\Z$, we have
$$
|\E[\chi(\xi)]|\le\exp(-\alpha/p^{2a}),
$$
where $\chi(\xi)$ means evaluation at the reduction of $\xi$ modulo $p^a$.
\end{lemma}

For the sharper estimates, we use the following reduction to two-point laws, following Lee \cite[Lemma~2.1]{lee}. As in the author's previous work \cite{rational}, this allows us to keep track of the leading coefficient of $\alpha$ in the Fourier damping.

\begin{lemma}[Two-point reduction]\label[lemma]{lem:two-point}
Let $0<\alpha\le 1/2$ and $a\ge 1$. Every $\alpha$-balanced probability law on $\Z/p^a\Z$ is a convex combination of the laws of $b+uX$, where $b\in\Z/p^a\Z$, $u\in(\Z/p^a\Z)^\times$, and $X$ is Bernoulli with parameter $\alpha$.
\end{lemma}
\begin{proof}
The residue-class mass vector belongs to the polytope cut out by $0\le w_i\le 1-\alpha$ and $\sum_i w_i=1$. At each vertex, at most one coordinate lies strictly between $0$ and $1-\alpha$. Since $\alpha\le 1/2$, the vertices have two nonzero coordinates, of masses $1-\alpha$ and $\alpha$. For each of the two residue classes, choose a lift according to the conditional distribution of the original law in that class. Mixing these lifted two-point laws according to the convex decomposition of the residue-class mass vector gives the original distribution. The difference between the two lifts is a unit.
\end{proof}

For a complex number $z$ on the unit circle, put $c_\alpha(z):=|1-\alpha+\alpha z|$. This is the absolute Fourier factor of a Bernoulli$(\alpha)$ variable at $z$. By \Cref{lem:character-damping}, if $z\ne1$ is a $p^a$th root of unity and $0<\alpha\le1/2$, then
$$
c_\alpha(z)\le\exp(-\alpha/p^{2a}).
$$
In particular, for a fixed finite abelian $p$-group $G$, we have $c_\alpha(z)\le\exp(-c_G\alpha)$ whenever $z\ne1$ has order dividing the exponent of $G$, for a constant $c_G>0$ depending only on $G$. To obtain sharper estimates, we use the law of cosines to write
$$
c_\alpha(z)^2=1-2\alpha(1-\alpha)(1-\Re z),
$$
where $\Re z$ denotes the real part of $z$. Using the inequality $1-x\le e^{-x}$, we obtain
\begin{equation}\label{eq:fourier-damping}
c_\alpha(z)\le \exp(-\alpha(1-\alpha)(1-\Re z)).
\end{equation}
We shall also use the expansion
\begin{equation}\label{eq:fourier-expansion}
\log c_\alpha(z)=-\alpha(1-\Re z)+O(\alpha^2),
\end{equation}
which is uniform in $|z|=1$ for $\alpha$ sufficiently small.

The key observation for the sharp thresholds is that character orthogonality gives
\begin{equation}\label{eq:character-orthogonality}
\frac{1}{|U|}\sum_{v\in U}(1-\Re\chi(v))=1
\end{equation}
for every nontrivial character $\chi$ of a finite abelian group $U$. The above orthogonality identity allows us to obtain a sharper estimate without requiring any independence among the character values. We next record an extension of the averaged Fourier estimate from the author's previous work \cite[Lemma~3.5]{rational} to arbitrary finite abelian groups.
\begin{lemma}[Averaged Fourier damping]\label[lemma]{lem:averaged-fourier}
Let $U$ be a finite abelian group, and let $\chi_1,\ldots,\chi_s$ be nontrivial characters of $U$, where $s\ge1$. For $0<\alpha\le1/2$, we have
\begin{equation}\label{eq:averaged-fourier}
\frac{1}{|U|}\sum_{v\in U}\prod_{a=1}^s c_\alpha(\chi_a(v))\le \frac{1+e^{-2\alpha(1-\alpha)s}}{2}.
\end{equation}
\end{lemma}
\begin{proof}
By \eqref{eq:character-orthogonality},
$$
\frac{1}{|U|}\sum_{v\in U}\sum_{a=1}^s(1-\Re \chi_a(v))=s.
$$
By convexity, for $0\le y\le 2s$,
$$
e^{-\alpha(1-\alpha)y}\le 1-\frac{1-e^{-2\alpha(1-\alpha)s}}{2s}y.
$$
Combining these observations with \eqref{eq:fourier-damping}, we obtain
\begin{align*}
\frac{1}{|U|}\sum_{v\in U}\prod_{a=1}^s c_\alpha(\chi_a(v))
&\le \frac{1}{|U|}\sum_{v\in U}\exp\left(-\alpha(1-\alpha)\sum_{a=1}^s(1-\Re \chi_a(v))\right)\\
&\le 1-\frac{1-e^{-2\alpha(1-\alpha)s}}{2s}\cdot s\\
&=\frac{1+e^{-2\alpha(1-\alpha)s}}{2}.
\end{align*}
This completes the proof.
\end{proof}

\section{The random matrix setting}\label{sec:matrix}

In this section, we prove \Cref{thm:cheong-yu,thm:matrix-weak,thm:matrix-expectation}. Our main strategy is to combine the resultant distribution method with refined Fourier estimates for surjection moments, which allow us to establish polynomial cokernel universality and control the degrees of the distinguished factors.

\subsection{Polynomial cokernel universality}\label{subsec:cokernel}
We first establish the fixed-target surjection moment estimate that will be used to prove \Cref{thm:cheong-yu}. 

\begin{prop}[Fixed-target surjection moments]\label[prop]{prop:fixed-target}
Let $A_n\in\Mat_n(\Z_p)$ have independent $\alpha_n$-balanced entries, and let $G$ be a fixed finite $\Z_p[x]$-module whose underlying additive group is a finite abelian $p$-group. Set $X_n=\Cok_{\Z_p[x]}(xI_n-A_n)$. Under $n\alpha_n-\log n\to+\infty$, we have
$$
\E[\#\Sur_{\Z_p[x]}(X_n,G)]\longrightarrow 1.
$$
\end{prop}

\begin{proof}[Proof of \Cref{thm:cheong-yu}, assuming \Cref{prop:fixed-target}]
Assume $n\alpha_n-\log n\to+\infty$. Fix $k\ge 1$ and put $R_k=(\Z/p^k\Z)[x]/(Z)$. Let $G$ be any finite $R_k$-module, and let $T$ denote the action of $x$ on $G$. Write $A_n^{(k)}$ for the reduction of $A_n$ modulo $p^k$. The $R_k$-linear surjections from $\Cok(Z(A_n^{(k)}))$ to $G$ are in bijection with the surjective $\Z_p$-linear maps $g:\Z_p^n\to G$ satisfying $gA_n=Tg$. Indeed, such a map automatically kills $Z(A_n)\Z_p^n$ because $Z(T)=0$, and it factors through reduction modulo $p^k$. Equivalently, these are the $\Z_p[x]$-linear surjections from $X_n=\Cok_{\Z_p[x]}(xI_n-A_n)$ to $G$. By \Cref{prop:fixed-target}, their expected number tends to one.

The moment-determination theorem of Sawin-Wood \cite[Theorem~1.6 and Lemma~6.3]{sawinWood}, in the form of Cheong-Yu \cite[Theorem~3.4]{cheongYu}, implies convergence to the same distribution as for the Haar matrix over $\Z/p^k\Z$. To recover the full cokernel, fix a finite $R$-module $G$ and choose $k$ so that $p^{k-1}G=0$. By Cheong-Yu \cite[Lemma~3.1]{cheongYu}, the events $$\Cok(Z(A_n))\simeq_R G \text{ and } \Cok(Z(A_n^{(k)}))\simeq_{R_k}G$$ 
are equivalent. Therefore, the point probabilities converge to the Haar point probabilities, whose explicit formula is given by Cheong-Yu \cite[Theorem~1.3]{cheongYu}. 
\end{proof}

The key ingredient in the proof of \Cref{prop:fixed-target} is the following Fourier estimate. 

\begin{prop}[Endpoint absolute Fourier estimate]\label[prop]{prop:endpoint-fourier}
Let $G$ be a fixed finite abelian $p$-group, and let $m_{ij}$, $1\le i,j\le n$, have arbitrary $\alpha_n$-balanced laws on $\Z_p$. Write $\widehat G$ for the character group of $G$. If $n\alpha_n-\log n\to+\infty$, then
\begin{equation}\label{eq:fixed-fourier-sum}
|G|^{-n}\sum_{\substack{g\in G^n,\ h\in\widehat G^n\\ h_j(g_i)\ne 1\text{ for some }i,j}}\prod_{i,j=1}^n|\E[h_j(m_{ij}g_i)]|=o(1),
\end{equation}
uniformly over the entry laws.
\end{prop}

\begin{proof}[Proof of \Cref{prop:fixed-target}, assuming \Cref{prop:endpoint-fourier}]
We may replace $\alpha_n$ by $\min\{\alpha_n,2\log n/n\}$, so that $n\alpha_n=O(\log n)$ and $n\alpha_n-\log n\to+\infty$ is preserved. The trivial group is immediate; henceforth let $G$ be nontrivial and let $T$ denote multiplication by $x$ on $G$. Write $m_{ij}$ for the entries of $A_n$. A $\Z_p[x]$-linear map from $\Z_p[x]^n$ to $G$ is determined by the images $g_1,\ldots,g_n$ of the standard basis vectors. It factors through $X_n$ exactly when $gA_n=Tg$, where $g=(g_1,\ldots,g_n)$. Under this condition, the $\Z_p$-span of the $g_i$ is stable under $T$, so the resulting map is surjective precisely when the $g_i$ generate the additive group $G$. By Fourier inversion and independence of the entries,
\begin{align*}
\P(gA_n=Tg)
&=|G|^{-n}\sum_{h\in\widehat G^n}\prod_{j=1}^n h_j(-Tg_j)\prod_{i,j=1}^n\E[h_j(m_{ij}g_i)].
\end{align*}
The term with every $h_j$ trivial contributes $|G|^{-n}$ for each $g$. Since the proportion of tuples generating the fixed group $G$ tends to one, it suffices to show that the remaining absolute sum is $o(1)$. For a generating tuple $g$, a nontrivial $h$ has $h_j(g_i)\ne 1$ for some $i,j$. The nontrivial Fourier modes are therefore bounded in absolute value by the sum in \Cref{prop:endpoint-fourier}, which tends to zero. This proves the proposition.
\end{proof}

We now turn to the proof of \Cref{prop:endpoint-fourier}. We follow the Fourier analysis in the author's previous work \cite[Section~3.1]{rational}, with the duality between subspaces replaced by the duality between subgroups of a finite abelian group and their annihilators. We use the Fourier estimates collected in \Cref{subsec:fourier-estimates}.

In the proof of \Cref{prop:endpoint-fourier}, we may assume $G$ is nontrivial and replace $\alpha_n$ by $\min\{\alpha_n,\allowbreak 2\log n/n\}$ for sufficiently large $n$, retaining the same notation. Thus $n\alpha_n-\log n\to+\infty$, $n\alpha_n=O(\log n)$ and $0<\alpha_n\le1/2$. By \Cref{lem:two-point}, applied modulo the exponent of $G$, it suffices to prove that
\begin{equation}\label{eq:reduced-fourier-sum}
|G|^{-n}\sum_{\substack{g\in G^n,\ h\in\widehat G^n\\ h_j(g_i)\ne1\text{ for some }i,j}}\prod_{i,j=1}^n c_{\alpha_n}(h_j(u_{ij}g_i))=o(1)
\end{equation}
uniformly over units $u_{ij}\in\Z_p^\times$. Indeed, the left-hand side of \eqref{eq:fixed-fourier-sum} is separately convex in the entry laws, and for a two-point law $b_{ij}+u_{ij}X_{ij}$ the absolute Fourier factor is exactly $c_{\alpha_n}(h_j(u_{ij}g_i))$.

Following \cite[Section~3.1.3]{rational} and \cite[Section~2.3]{lee}, we fix a sufficiently small constant $\gamma>0$ depending only on $G$. A nonzero value $v\in G$ is called popular for $g$ if it occurs among $g_1,\ldots,g_n$ at least $\gamma n$ times. Let $A$ denote the set of popular nonzero values of $g$, and let $B$ denote the set of popular nontrivial characters of $h$, defined in the same way. Put $\eta:=(|G|-1)\gamma$. At most $\eta n$ coordinates of $g$ lie outside $A\cup\{0\}$, and at most $\eta n$ coordinates of $h$ lie outside $B\cup\{1\}$, where $1$ denotes the trivial character.

Unlike the large-support classification in \cite{rational}, we allow $A$ or $B$ to be empty. This allows us to treat all the tuples occurring in \eqref{eq:reduced-fourier-sum} within the same classification, without a separate small-support argument. We divide these tuples into three cases:
\begin{enumerate}
\item $\mathcal C_1$ (Nonorthogonal popular values): There exist $v\in A$ and $\chi\in B$ such that $\chi(v)\ne1$.
\item $\mathcal C_2$ (Incomplete orthogonal configuration): For every $(v,\chi)\in A\times B$, we have $\chi(v)=1$, and $(|A|+1)(|B|+1)<|G|$.
\item $\mathcal C_3$ (Complete orthogonal configuration): For every $(v,\chi)\in A\times B$, we have $\chi(v)=1$, and $(|A|+1)(|B|+1)=|G|$.
\end{enumerate}
To see that these cases are exhaustive, suppose that all the elements of $B$ are trivial on all the elements of $A$, and let $H$ be the subgroup of $G$ generated by $A$. Write $H^\perp:=\{\chi\in\widehat G:\chi|_H=1\}$. Then $A\subseteq H\setminus\{0\}$ and $B\subseteq H^\perp\setminus\{1\}$, so that
$$
|A|+1\le |H|,\qquad |B|+1\le |H^\perp|,\qquad |H||H^\perp|=|G|.
$$
In particular, $(|A|+1)(|B|+1)\le |G|$. In Case $\mathcal C_3$, equality holds throughout, which forces $A=H\setminus\{0\}$ and $B=H^\perp\setminus\{1\}$. The subgroup $H$ is uniquely determined by $A$, and may be trivial or equal to $G$.

We first treat Cases $\mathcal C_1$ and $\mathcal C_2$, following \cite[Propositions~2.6 and 2.7]{lee} and \cite[Section~3.1.3]{rational}. Then Case $\mathcal C_3$ requires a more precise estimate, for which we use \Cref{lem:averaged-fourier}.

\begin{prop}[Nonorthogonal popular values]\label[prop]{lem:fourier-case1}
The contribution to the left-hand side of \eqref{eq:reduced-fourier-sum} from Case $\mathcal C_1$ is $o(1)$, uniformly over the units $u_{ij}$.
\end{prop}
\begin{proof}
In Case $\mathcal C_1$, a nonorthogonal popular pair occurs at least $\gamma^2n^2$ times. If $\chi(v)\ne1$, then $\chi(u_{ij}v)\ne1$ as well, since $u_{ij}$ is a unit and $\chi(v)$ has $p$-power order. By \Cref{lem:character-damping}, all these pairs contribute Fourier factors bounded by $\exp(-c_G\alpha_n)$ for a constant $c_G>0$ depending only on $G$. There are at most $|G|^{2n}$ pairs of tuples, so their normalized contribution is at most
$$
\exp(n\log|G|-c_G\gamma^2n^2\alpha_n)=o(1).
$$
\end{proof}

\begin{prop}[Incomplete orthogonal configuration]\label[prop]{lem:fourier-case2}
For $\gamma>0$ sufficiently small in terms of $G$, the contribution to the left-hand side of \eqref{eq:reduced-fourier-sum} from Case $\mathcal C_2$ is $o(1)$.
\end{prop}

To prove this proposition, we use a counting estimate analogous to \cite[Lemma~3.11]{rational}. Write $\mathcal H(x):=-x\log x-(1-x)\log(1-x)$ for the binary entropy function, with $\mathcal H(0)=\mathcal H(1)=0$.
\begin{lemma}[Counting words with rare exceptional symbols]\label[lemma]{lem:rare-exceptional-symbols}
Let $E$ be a subset of a finite set of cardinality $|G|$, with $a:=|E|\ge1$. For $0<\eta<1/2$, the number of words of length $n$ with at most $\eta n$ coordinates outside $E$ is at most
$$
(n+1)a^n\exp(n[\mathcal H(\eta)+\eta\log|G|]).
$$
\end{lemma}
\begin{proof}
For exactly $k$ exceptional coordinates, there are at most $\binom nk a^{n-k}|G|^k$ words. Since $k\le\eta n<n/2$, we have $\binom nk\le\exp(n\mathcal H(\eta))$ and $|G|^k\le\exp(\eta n\log|G|)$. Summing over $k$ proves the lemma.
\end{proof}

\begin{proof}[Proof of \Cref{lem:fourier-case2}]
There are only finitely many possible pairs $(A,B)$. Fix such a pair arising in Case $\mathcal C_2$. By the definition of popular values, at most $\eta n$ coordinates of $g$ lie outside $A\cup\{0\}$, and the same holds for $h$ with $B\cup\{1\}$. Bounding all Fourier factors by one, \Cref{lem:rare-exceptional-symbols} shows that the normalized contribution from this pair is at most
$$
(n+1)^2\left(\frac{(|A|+1)(|B|+1)}{|G|}\right)^n\exp(2n[\mathcal H(\eta)+\eta\log|G|]).
$$
Since $(|A|+1)(|B|+1)<|G|$, this is at most
$$
(n+1)^2\exp(n[\log(1-|G|^{-1})+2\mathcal H(\eta)+2\eta\log|G|]).
$$
The exponent is negative for sufficiently small $\gamma$, since $\eta=(|G|-1)\gamma\to0$ as $\gamma\to0$. Summing over the finitely many possible pairs $(A,B)$ proves the proposition.
\end{proof}

We finally consider Case $\mathcal C_3$. As observed above, there is a subgroup $H\le G$ such that $A=H\setminus\{0\}$ and $B=H^\perp\setminus\{1\}$. Following the two-block decomposition in \cite[Proposition~2.10]{lee} and \cite[Lemma~3.12]{rational}, put
$$
X:=\{i:g_i\notin H\},\qquad Y:=\{j:h_j\notin H^\perp\},\qquad s:=|X|,\qquad t:=|Y|.
$$
By the definition of popular values, $0\le s,t\le\eta n$. Moreover, $s+t\ge1$, since otherwise all pairings would be trivial and the pair of tuples would not occur in \eqref{eq:reduced-fourier-sum}.

\begin{lemma}[Two-block Fourier estimate]\label[lemma]{lem:two-block-fourier}
For a fixed subgroup $H\le G$ and fixed exceptional support sizes $s,t$, the contribution from tuples in Case $\mathcal C_3$ associated with $H$ to the left-hand side of \eqref{eq:reduced-fourier-sum} is at most
\begin{equation}\label{eq:two-block-fourier}
\binom ns\binom nt (|G|-1)^{s+t}\exp\bigg(-\frac{n-t}{2}(1-e^{-2\alpha_n(1-\alpha_n)s})-\frac{n-s}{2}(1-e^{-2\alpha_n(1-\alpha_n)t})\bigg).
\end{equation}
The estimate remains valid if $H$ is trivial or equal to $G$, or if $s=0$ or $t=0$.
\end{lemma}
\begin{proof}
Fix the sets $X,Y$ and the values $g_i\notin H$ for $i\in X$ and $h_j\notin H^\perp$ for $j\in Y$. The remaining coordinates satisfy $g_i\in H$ for $i\notin X$ and $h_j\in H^\perp$ for $j\notin Y$. To obtain an upper bound, we allow the remaining coordinates to take arbitrary values in $H$ and $H^\perp$, respectively, dropping the popularity restrictions.

We divide the Fourier factors into four rectangular blocks according to whether $i\in X$ and $j\in Y$. The factors with $i\in X$ and $j\in Y$ can be bounded by one. If $i\notin X$ and $j\notin Y$, then $g_i\in H$ and $h_j\in H^\perp$, so $h_j(u_{ij}g_i)=1$. Hence only the two remaining rectangular blocks need to be estimated.

Consider first the factors with $i\in X$ and $j\notin Y$. For each fixed $j\notin Y$, the maps $h\mapsto h(u_{ij}g_i)$, $i\in X$, are nontrivial characters of $H^\perp$. Indeed, if one of these maps were trivial, then $u_{ij}g_i$ would belong to $(H^\perp)^\perp=H$, and hence $g_i\in H$, a contradiction. By \Cref{lem:averaged-fourier},
$$
\sum_{h_j\in H^\perp}\prod_{i\in X}c_{\alpha_n}(h_j(u_{ij}g_i))\le |H^\perp|\frac{1+e^{-2\alpha_n(1-\alpha_n)s}}{2}.
$$
Summing over all the coordinates $h_j$ with $j\notin Y$ gives at most
$$
|H^\perp|^{n-t}\left(\frac{1+e^{-2\alpha_n(1-\alpha_n)s}}{2}\right)^{n-t}.
$$
Similarly, for each $i\notin X$, the maps $g\mapsto h_j(u_{ij}g)$, $j\in Y$, are nontrivial characters of $H$. Applying \Cref{lem:averaged-fourier} and summing over all $g_i\in H$ with $i\notin X$ gives at most
$$
|H|^{n-s}\left(\frac{1+e^{-2\alpha_n(1-\alpha_n)t}}{2}\right)^{n-s}.
$$
These two estimates can be multiplied because they involve disjoint sets of coordinates. If $s=0$ or $t=0$, the corresponding product of Fourier factors is empty and equals one, so the same bounds remain valid. The argument also applies to $H=\{0\}$ and $H=G$: whenever the relevant group is trivial, a nonempty family of nontrivial characters of that group cannot arise from an admissible choice of exceptional coordinates.

There are $\binom ns\binom nt$ choices of $X,Y$, and at most $(|G|-|H|)^s(|G|-|H^\perp|)^t$ choices of the exceptional values (with the convention $0^0=1$). Combining these counts with the preceding estimates and using $|H||H^\perp|=|G|$, we find that the normalized contribution is at most
\begin{align*}
&\binom ns\binom nt\left(\frac{|G|}{|H|}-1\right)^s\left(\frac{|G|}{|H^\perp|}-1\right)^t\\
&\hspace{2em}\times\left(\frac{1+e^{-2\alpha_n(1-\alpha_n)s}}{2}\right)^{n-t}\left(\frac{1+e^{-2\alpha_n(1-\alpha_n)t}}{2}\right)^{n-s}.
\end{align*}
Using $1-x\le e^{-x}$ and bounding the two counting bases by $|G|-1$ gives \eqref{eq:two-block-fourier}.
\end{proof}

\begin{lemma}[Two-support summation]\label[lemma]{lem:two-support-sum}
For every sufficiently small fixed $\eta>0$ depending only on $G$, the sum of the right-hand side of \eqref{eq:two-block-fourier} over $0\le s,t\le\eta n$ with $s+t\ge1$ is $o(1)$.
\end{lemma}
\begin{proof}
The proof follows \cite[Lemma~3.13]{rational}. Recall that $n\alpha_n=O(\log n)$ and $n\alpha_n-\log n\to+\infty$. Write $r:=s+t$. We first consider $1\le r\le n/(\log n)^2$. Using $1-e^{-x}\ge x-x^2/2$ for $x\ge0$, we have
\begin{align*}
\frac{n-t}{2}(1-e^{-2\alpha_n(1-\alpha_n)s})+\frac{n-s}{2}(1-e^{-2\alpha_n(1-\alpha_n)t})&\ge n\alpha_n(1-\alpha_n)r-n\alpha_n^2(s^2+t^2)-2\alpha_n st\\
&\ge r(n\alpha_n-O(1)),
\end{align*}
where the last inequality follows from $n\alpha_n^2=o(1)$, $n\alpha_n^2r=O(1)$ and $\alpha_n r=o(1)$. By Vandermonde's identity, $\sum_{s+t=r}\binom ns\binom nt=\binom{2n}{r}$. Consequently, for a constant $C>0$ depending only on $G$, the sum over this range is at most
\begin{align*}
\sum_{r=1}^{\lfloor n/(\log n)^2\rfloor}\binom{2n}{r}(|G|-1)^r e^{-r(n\alpha_n-O(1))}
&\le (1+Ce^{-n\alpha_n})^{2n}-1\\
&\le \exp(2Cne^{-n\alpha_n})-1=o(1).
\end{align*}

We next consider $n/(\log n)^2<r\le2\eta n$. Since $s,t\le\eta n$ and $(1-e^{-u})+(1-e^{-v})\ge1-e^{-(u+v)}$ for $u,v\ge0$, the nonnegative quantity appearing with a minus sign in the exponent of \eqref{eq:two-block-fourier} is at least
$$
\frac{(1-\eta)n}{2}(1-e^{-2\alpha_n(1-\alpha_n)r}).
$$
Suppose first that $2\alpha_n(1-\alpha_n)r\le1$. Using $1-e^{-x}\ge(1-e^{-1})x$ for $0\le x\le1$, the preceding lower bound is at least
$$
\frac{(1-\eta)(1-e^{-1})}{2}r\log n,
$$
where we used $\alpha_n\le1/2$ and $n\alpha_n\ge\log n$ for sufficiently large $n$. On the other hand, since $r>n/(\log n)^2$,
$$
\log\left(\binom{2n}{r}(|G|-1)^r\right)\le r\log\left(2e(|G|-1)(\log n)^2\right)=O_G(r\log\log n).
$$
Thus the exponential decay of order $r\log n$ dominates the combinatorial factor, and summing over this range gives $o(1)$.

Finally, suppose that $2\alpha_n(1-\alpha_n)r>1$. In this case the nonnegative quantity in the exponent of \eqref{eq:two-block-fourier} is at least $(1-\eta)(1-e^{-1})n/2$. Meanwhile, the entropy bound gives
$$
\sum_{r\le2\eta n}\binom{2n}{r}(|G|-1)^r\le (2n+1)\exp(2n[\mathcal H(\eta)+\eta\log(|G|-1)]).
$$
Choose $\eta>0$ sufficiently small that
$$
2\mathcal H(\eta)+2\eta\log(|G|-1)<\frac{(1-\eta)(1-e^{-1})}{2}.
$$
Then the contribution from this range is exponentially small. Combining the three ranges proves the lemma.
\end{proof}

\begin{prop}[Complete orthogonal configuration]\label[prop]{lem:fourier-case3}
For $\gamma>0$ sufficiently small in terms of $G$, the contribution to the left-hand side of \eqref{eq:reduced-fourier-sum} from Case $\mathcal C_3$ is $o(1)$, uniformly over the units $u_{ij}$.
\end{prop}
\begin{proof}
For each pair $(g,h)$ in Case $\mathcal C_3$, the subgroup $H$ is uniquely determined by $A$, and the exceptional support sizes satisfy $0\le s,t\le\eta n$ and $s+t\ge1$. For a fixed subgroup $H$, \Cref{lem:two-block-fourier,lem:two-support-sum} give a contribution of $o(1)$ provided $\eta=(|G|-1)\gamma$ is sufficiently small. Since the number of subgroups of $G$ is finite and independent of $n$, summing over these subgroups completes the proof.
\end{proof}

Finally, we are ready for the proof of \Cref{prop:endpoint-fourier}.
\begin{proof}[Proof of \Cref{prop:endpoint-fourier}]
The assertion is immediate if $G$ is trivial. Otherwise, choose $\gamma>0$ sufficiently small for the estimates in \Cref{lem:fourier-case2} and \Cref{lem:two-support-sum}. Every pair of tuples occurring in \eqref{eq:reduced-fourier-sum} belongs to exactly one of Cases $\mathcal C_1$, $\mathcal C_2$ and $\mathcal C_3$. Their contributions are $o(1)$ by \Cref{lem:fourier-case1,lem:fourier-case2,lem:fourier-case3}, respectively. Since these estimates hold uniformly over the units $u_{ij}$, the two-point reduction preceding \eqref{eq:reduced-fourier-sum} gives \eqref{eq:fixed-fourier-sum}.
\end{proof}

\subsection{Weak convergence}\label{subsec:matrix-weak}
We first establish convergence of the distinguished factors introduced in \Cref{subsec:resultant-method}. Let $F_1,F_2,\ldots$ and $d_i=\deg F_i$ be as in that subsection. For each $i\ge1$, denote by $\lambda^{(i)}$ the partition describing the $F_i$-primary component of $\Cok_{\F_p[x]}(xI_n-\overline A_n)$; thus this component is isomorphic to $\bigoplus_j\F_p[x]/(F_i^{\lambda_j^{(i)}})$. For any finite set $S\subseteq\Z_{>0}$, we have by \eqref{eq:distinguished-degree}
\begin{equation}\label{eq:matrix-degree}
\deg P_{A_n}^S=\sum_{i\in S}d_i|\lambda^{(i)}|,
\end{equation}
where $|\lambda|$ denotes the sum of the parts of a partition.

\begin{prop}\label[prop]{prop:matrix-distinguished-limit}
Suppose that $A_n$ has independent $\alpha_n$-balanced entries in $\Z_p$ and that $n\alpha_n-\log n\to+\infty$. For every finite set $S\subseteq\Z_{>0}$, we have
$$
P_{A_n}^S\overset{d}{\longrightarrow}Q_\infty^{\mathrm{Haar},S},
$$
where $Q_\infty^{\mathrm{Haar},S}$ is the random polynomial in \Cref{prop:haar-limits}.
\end{prop}
\begin{proof}
Let $Z\in\mathscr P^S$ be fixed. The assertion for $Z=1$ is immediate, so we assume that $\deg Z\ge1$. By \eqref{eq:resultant-distinguished} and the identity of resultants and determinants,
\begin{equation}\label{eq:matrix-resultant}
\val(\Res(P_{A_n}^S,Z))=\val(\Res(P_{A_n},Z))=\val(\det Z(A_n)).
\end{equation}
The last expression equals $\log_p|\Cok(Z(A_n))|$ if the cokernel is finite and $\infty$ otherwise. By \Cref{thm:cheong-yu}, its distribution converges to the corresponding Haar limiting distribution. By \Cref{prop:haar-limits} and the continuity of the resultant valuation with values in $\Z_{\ge0}\cup\{\infty\}$, this is the distribution of $\val(\Res(Q_\infty^{\mathrm{Haar},S},Z))$.

To check degree tightness, recall that in \cite{rational} we proved the joint convergence of $(\lambda^{(i)})_{i\in S}$ to the corresponding primary partitions in the Haar limit under $n\alpha_n-\log n\to+\infty$. In particular, \eqref{eq:matrix-degree} implies tightness of $\deg P_{A_n}^S$. The first two parts of \Cref{thm:resultant-method} now give the desired convergence.
\end{proof}

\begin{proof}[Proof of \Cref{thm:matrix-weak}]
Assume $n\alpha_n-\log n\to+\infty$. Fix $K_1,\ldots,K_m$ and $U$ as in the theorem, and choose a finite set $S\subseteq\Z_{>0}$ as in \Cref{subsec:resultant-method}, so that $\mathcal O_{K_j}^{\mathrm{new}}\subseteq\bigcup_{i\in S}\mathcal U_i$ for each $j$. By \Cref{prop:matrix-distinguished-limit}, $P_{A_n}^S$ converges weakly to $Q_\infty^{\mathrm{Haar},S}$, which is almost surely squarefree by \Cref{prop:haar-limits}. Combining \eqref{eq:root-count-distinguished} with the third part of \Cref{thm:resultant-method}, we obtain
$$
Z_U(P_{A_n})=Z_U(P_{A_n}^S)\overset{d}{\longrightarrow}Z_U(Q_\infty^{\mathrm{Haar},S})\overset{d}{=}Z_U^{\mathrm{Haar}}.
$$
\end{proof}

\subsection{Convergence of expectations}\label{subsec:matrix-expectation}
The proof of \Cref{thm:matrix-expectation} requires the moment tightness condition in \Cref{thm:resultant-method} for the degrees in \eqref{eq:matrix-degree}. Since the degree of the distinguished factor is a finite weighted sum of the sizes of the primary partitions $\lambda^{(i)}$, it suffices to establish moment bounds for each $\lambda^{(i)}$ separately. Moreover, since $|\lambda^{(i)}|\leq \lambda^{(i)}_1\ell(\lambda^{(i)})$ and the moments of $\ell(\lambda^{(i)})$ can be controlled using fixed-target surjection moments, the main task is to control the largest part $\lambda^{(i)}_1$. For this purpose, we study surjections onto the cyclic targets $\F_p[x]/(F_i^j)$. Throughout this subsection, fix $m\ge1$ and suppose that $n\alpha_n\ge(m+2)\log n$ for sufficiently large $n$. By decreasing the balance parameter if necessary, we may assume that $\alpha_n=(m+2)\log n/n$ for sufficiently large $n$.

We first establish a Fourier estimate for spanning tuples with small supports. In this setting, the averaged Fourier bound in \Cref{lem:averaged-fourier} allows us to avoid the classification used in \Cref{subsec:cokernel}.
\begin{lemma}[Fourier estimate for tuples with small supports]\label[lemma]{lem:sparse-coordinate-fourier}
Fix $k\ge1$ and let $G=\F_p^k$. For a sufficiently small constant $\delta>0$ depending only on $p,k,m$, let $\mathcal D$ denote the set of tuples $g\in G^n$ which span $G$ and satisfy $\#\{i:g_i\ne0\}\le\delta n$. Then, uniformly over $u_{ij}\in\F_p^\times$, we have
$$
|G|^{-n}\sum_{g\in\mathcal D}\prod_{j=1}^n\left(\sum_{h\in\widehat G}\prod_{i=1}^n c_{\alpha_n}(h(u_{ij}g_i))\right)=O_{p,k,m}(n^{-k(m+1)}).
$$
\end{lemma}
\begin{proof}
For $g\in\mathcal D$, put $s=\#\{i:g_i\ne0\}$. Since $g$ spans $G$, we have $k\le s\le\delta n$. For each $i$ with $g_i\ne0$, the map $h\mapsto h(u_{ij}g_i)$ is a nontrivial character of $\widehat G$. Applying \Cref{lem:averaged-fourier} to $\widehat G$, we obtain
$$
\frac1{|G|}\sum_{h\in\widehat G}\prod_{i=1}^n c_{\alpha_n}(h(u_{ij}g_i))\le\frac{1+e^{-2\alpha_n(1-\alpha_n)s}}2.
$$
Since there are at most $\binom ns(|G|-1)^s$ tuples with support of size $s$, it suffices to show that
\begin{equation}\label{eq:sparse-support-sum}
\sum_{s=k}^{\lfloor\delta n\rfloor}\binom ns(|G|-1)^s\left(\frac{1+e^{-2\alpha_n(1-\alpha_n)s}}2\right)^n=O_{p,k,m}(n^{-k(m+1)}).
\end{equation}
For $s\le n/(\log n)^2$, using $1-e^{-x}\ge x-x^2/2$ and $n\alpha_n=(m+2)\log n$, we have
$$
\left(\frac{1+e^{-2\alpha_n(1-\alpha_n)s}}2\right)^n\le e^{-s(n\alpha_n-O_m(1))}.
$$
Consequently, the contribution from this range is at most
$$
\sum_{s=k}^\infty\frac{(O_{p,k,m}(1)n^{-m-1})^s}{s!}=O_{p,k,m}(n^{-k(m+1)}).
$$
For $s>n/(\log n)^2$ with $\alpha_ns\le1$, the Fourier factor in \eqref{eq:sparse-support-sum} is bounded by $\exp(-c n\alpha_ns)$ for some absolute constant $c>0$, whereas $\binom ns(|G|-1)^s\le\exp(O_{p,k}(s\log\log n))$. Thus the contribution from this range is $O_{p,k,m}(\exp(-c'n/\log n))$ for some $c'>0$.

Finally, for $\alpha_ns>1$, the Fourier factor is bounded by $((1+e^{-1})/2)^n$ for sufficiently large $n$. On the other hand, the sum of the counting factors for $s\le\delta n$ is at most $(n+1)\exp(n[\mathcal H(\delta)+\delta\log(|G|-1)])$, where $\mathcal H$ is the binary entropy function. Taking $\delta$ sufficiently small, we see that the contribution from this range is exponentially small. This proves \eqref{eq:sparse-support-sum} and completes the proof.
\end{proof}

\begin{prop}[Tail bound for the largest primary part]\label[proposition]{prop:primary-tail}
Fix a monic irreducible polynomial $F\in\F_p[x]$, put $q=p^{\deg F}$, and let $\lambda=(\lambda_1,\lambda_2,\ldots)$ be the partition describing the $F$-primary component of $\Cok_{\F_p[x]}(xI_n-\overline A_n)$. Suppose that $A_n\in\Mat_n(\Z_p)$ has independent $\alpha_n$-balanced entries and that $n\alpha_n\ge(m+2)\log n$ for sufficiently large $n$. Uniformly for $1\le j\le\lfloor(m+1/2)\log n/\log q\rfloor$, we have
$$
\P(\lambda_1\ge j)=O_q(q^{-j})+O_{p,F,m}(jn^{-m-1}),
$$
where we take $\lambda_1=0$ if $\lambda$ is empty.
\end{prop}

Before starting the proof, we briefly explain our strategy. Write $X_n=\Cok_{\F_p[x]}(xI_n-\overline A_n)$ and $G_j=\F_p[x]/(F^j)$, with $G_0=\{0\}$. Observe that the event $\lambda_1\ge j$ is equivalent to the existence of a surjection from $X_n$ onto $G_j$. Thus, our goal is to estimate the probability of the existence of such a surjection.

By \Cref{lem:two-point}, applied modulo $p$, we may condition on the mixture choices so that the reductions of the entries $m_{i\ell}$ have the form $b_{i\ell}+u_{i\ell}X_{i\ell}$, where $u_{i\ell}\in\F_p^\times$ and the $X_{i\ell}$ are independent Bernoulli random variables with parameter $\alpha_n$. All estimates below will be uniform in these choices. A surjection from $X_n$ onto $G_j$ is determined by a spanning tuple $g\in G_j^n$ satisfying $g\overline A_n=xg$.

The difficulty in estimating the expected number of such surjections comes from the fact that the dimension of $G_j$ may grow with $n$. In particular, we need to control the Fourier terms corresponding to a growing number of characters. To distinguish the tuples for which these terms are easy to control from those requiring more delicate estimates, we introduce the following notion. For a tuple $g\in G^n$, where $G=G_j$, and for $h\in\widehat G$, put
$$
D_\ell(h):=\frac1n\sum_{i=1}^n(1-\Re h(u_{i\ell}g_i)),\qquad 1\le\ell\le n.
$$
Following the upper bound in \eqref{eq:fourier-damping}, we have
\begin{equation}\label{eq:averaged-character-damping}
\prod_{i=1}^n c_{\alpha_n}(h(u_{i\ell}g_i))\le e^{-n\alpha_n(1-\alpha_n)D_\ell(h)}.
\end{equation}
Note that $D_\ell(h)$ measures the strength of the Fourier damping associated with the character $h$ and the $\ell$th column of the matrix. If the $g_i$ were independently and uniformly distributed in $G$, then $\E[D_\ell(h)]=1$ for every nontrivial character $h$. Motivated by this observation, we fix constants $0<\tau<1$ and $0<\eta<\tau^2$, depending only on $m$, such that $(m+2)(1-\tau)>m+3/2$. We call a tuple $g$ \emph{robust} if $D_\ell(h)\ge1-\eta$ for every $\ell$ and every nontrivial $h\in\widehat G$. We call a surjection robust if its defining tuple is robust. Here $\eta$ specifies the robustness condition, while $\tau$ will be used to separate the characters with particularly weak Fourier damping from the remaining characters. The condition $\eta<\tau^2$ will allow us to bound the number of such characters at the first nonrobust quotient.

For robust surjections, the Fourier damping is sufficiently strong for every nontrivial character, and a direct application of Fourier inversion suffices to bound their expected number. For nonrobust surjections, however, there may be many characters with weak Fourier damping. In particular, the characters with small supports may span a subspace whose dimension grows with $n$, preventing us from directly applying \Cref{lem:sparse-coordinate-fourier}.

To overcome this difficulty, instead of studying nonrobust surjections onto $G_j$ directly, we consider the successive quotients
$$
G_j\twoheadrightarrow G_{j-1}\twoheadrightarrow\cdots\twoheadrightarrow G_0.
$$
Since robustness is preserved under taking quotients and $G_0$ is trivially robust, every nonrobust surjection onto $G_j$ has a first quotient $G_r$ at which robustness fails. We call a surjection onto $G_r$ \emph{first nonrobust} if it is nonrobust but its projection to $G_{r-1}$ is robust.

The advantage of considering first nonrobust surjections is that $\widehat G_{r-1}$ is a subspace of $\widehat G_r$ of codimension $\deg F$, and all its nontrivial characters still have sufficiently strong Fourier damping. As we will see, this allows us to bound both the number of characters with weak Fourier damping and the dimension of the subspace spanned by characters with small supports, independently of $r$ and $n$. We can then apply \Cref{lem:sparse-coordinate-fourier} to this subspace and control the remaining Fourier terms by averaging over lifts. Combining these estimates with the action of the automorphism groups of the targets and a union bound over the successive quotients will give the desired tail bound.

\begin{proof}
We first consider robust surjections onto $G=G_j$. By Fourier inversion, independence of the columns and \eqref{eq:averaged-character-damping}, the expected number of robust surjections onto $G$ is at most
$$
\left(1+|G|e^{-n\alpha_n(1-\alpha_n)(1-\eta)}\right)^n=1+o(1),
$$
uniformly for $|G|\le n^{m+1/2}$. It remains to estimate the probability of the existence of a first nonrobust surjection, which we do in the following three steps.

\medskip
\noindent\emph{Step 1. Fourier analysis of the first nonrobust quotient.} Let $g\in G_j^n$ be a spanning tuple which is nonrobust but whose projection to $G_{j-1}$ is robust. We use the robustness of its projection to $G_{j-1}$ to bound the number of characters with weak Fourier damping and to show that the characters with small supports span a subspace of bounded dimension. Identify $\widehat G_{j-1}$ with the subgroup of $\widehat G_j$ given by pullback along the quotient map. Fix $\ell$ and suppose that $h_1,\ldots,h_N$ are distinct characters in the same coset of $\widehat G_{j-1}$ satisfying $D_\ell(h_a)<1-\tau$. Put
$$
v_a:=n^{-1/2}(h_a(u_{i\ell}g_i))_{i=1}^n,\qquad v_0:=n^{-1/2}(1,\ldots,1).
$$
Then $\Re\langle v_a,v_0\rangle>\tau$, whereas $\Re\langle v_a,v_b\rangle\le\eta$ for $a\ne b$ by robustness of the projection to $G_{j-1}$. Hence, by the Cauchy-Schwarz inequality and the above bounds on the pairwise inner products, we have
$$N^2\tau^2\le \left\|\sum_{a=1}^N v_a\right\|^2=\sum_{a=1}^N\|v_a\|^2+2\sum_{1\le a<b\le N}\Re\langle v_a,v_b\rangle\le N+N(N-1)\eta,$$
which, together with $\eta<\tau^2$, implies $N\le(1-\eta)/(\tau^2-\eta)$. Since $\widehat G_j/\widehat G_{j-1}$ has cardinality $q$, we have
\begin{equation}\label{eq:weak-damping-count}
\#\{h\in\widehat G_j:D_\ell(h)<1-\tau\}\le\frac{q(1-\eta)}{\tau^2-\eta}.
\end{equation}

Put $d=\deg F$ and choose $\delta>0$ sufficiently small such that $2(d+1)\delta<1-\eta$ and $d\delta$ is small enough for \Cref{lem:sparse-coordinate-fourier} to apply for every $1\le k\le d$. For $h\in\widehat G$, write $\supp(hg):=\{i:h(g_i)\ne1\}$, and let $W$ be the $\F_p$-subspace of $\widehat G$ spanned by the characters with $|\supp(hg)|<\delta n$. We claim that $k:=\dim_{\F_p}W\le d$. Otherwise, we can choose $d+1$ linearly independent characters with supports smaller than $\delta n$. Since $\widehat G_j/\widehat G_{j-1}$ has dimension $d$, there exists a nontrivial character $h\in\widehat G_{j-1}$ obtained as a linear combination of these characters, with $|\supp(hg)|<(d+1)\delta n$. This gives $D_\ell(h)<2(d+1)\delta<1-\eta$, contradicting robustness of the projection to $G_{j-1}$.

Fix $W$ and a basis consisting of characters with supports smaller than $\delta n$. Under the natural evaluation map $G\to\widehat W$, the image $v$ of $g$ is a spanning tuple in $\widehat W^n$ with at most $k\delta n$ nonzero coordinates. Thus, identifying $\widehat W$ with $\F_p^k$, we have $v\in\mathcal D$ as in \Cref{lem:sparse-coordinate-fourier}, with support bound $d\delta n$. To separate the Fourier terms over this fixed-dimensional space from the remaining terms, put
$$
a_\ell(v)=\sum_{h\in W}\prod_{i=1}^n c_{\alpha_n}(h(u_{i\ell}g_i)),\qquad b_\ell(g)=\sum_{h\in\widehat G\setminus W}\prod_{i=1}^n c_{\alpha_n}(h(u_{i\ell}g_i)).
$$
The first sum depends only on $v$ and satisfies $a_\ell(v)\ge1$. Fourier inversion gives
\begin{equation}\label{eq:sparse-lift-probability}
\P(g\overline A_n=xg)\le |G|^{-n}\prod_{\ell=1}^n(a_\ell(v)+b_\ell(g)).
\end{equation}

\medskip
\noindent\emph{Step 2. Summing over the lifts.} We now show that, after summing over the lifts of a fixed $v$, the contribution from the characters outside $W$ is negligible. Choose a lift $g$ of $v$ uniformly at random. For every $h\notin W$ and every $\ell$, the values $h(u_{i\ell}g_i)$ are independent and uniform among the $p$th roots of unity as $i$ varies, since $h$ is nontrivial on the kernel of the evaluation map. In particular, $\E[D_\ell(h)]=1$. Since the random variables $1-\Re h(u_{i\ell}g_i)$ are independent, take values in $[0,2]$, and have mean one, Hoeffding's inequality gives
$$
\P(D_\ell(h)<1-\eta)\le e^{-\eta^2n/2}
$$
for every fixed $\ell$ and $h\notin W$. By a union bound, the proportion of lifts for which $D_\ell(h)<1-\eta$ for some $\ell$ and some $h\notin W$ is at most
$$
n|G|e^{-\eta^2n/2}\le n^{m+3/2}e^{-\eta^2n/2}=e^{-\Omega(n)}.
$$ For all other lifts, \eqref{eq:averaged-character-damping} gives $b_\ell(g)\le |G|e^{-n\alpha_n(1-\alpha_n)(1-\eta)}=o(n^{-1})$ uniformly in $\ell$. Since $a_\ell(v)\ge1$, we obtain
\begin{equation}\label{eq:typical-lifts}
\prod_{\ell=1}^n(a_\ell(v)+b_\ell(g))\le(1+o(1))\prod_{\ell=1}^n a_\ell(v).
\end{equation}
For the exceptional lifts, we retain only nonrobust tuples whose projections to $G_{j-1}$ are robust and for which $W$ is precisely the space constructed in the former step. Each $h\notin W$ has support of size at least $\delta n$, so its Fourier product is at most $\exp(-\delta n\alpha_n/p^2)$ by \Cref{lem:character-damping}. Combining \eqref{eq:averaged-character-damping} and \eqref{eq:weak-damping-count}, we have
$$
b_\ell(g)\le\frac{q(1-\eta)}{\tau^2-\eta}e^{-\delta n\alpha_n/p^2}+|G|e^{-n\alpha_n(1-\alpha_n)(1-\tau)}=o(1),
$$
uniformly in $\ell$. Consequently,
\begin{equation}\label{eq:exceptional-lifts}
\prod_{\ell=1}^n(a_\ell(v)+b_\ell(g))\le e^{o(n)}\prod_{\ell=1}^n a_\ell(v).
\end{equation}
The factor $e^{o(n)}$ is absorbed by the exponentially small proportion of exceptional lifts. Since there are $(|G|/|W|)^n$ lifts of $v$, combining \eqref{eq:sparse-lift-probability}, \eqref{eq:typical-lifts} and \eqref{eq:exceptional-lifts}, we see that for fixed $W$ of dimension $k\ge1$ and its chosen basis, the expected number of first nonrobust surjections under consideration is at most
$$
(1+o(1))|W|^{-n}\sum_{v\in\mathcal D}\prod_{\ell=1}^n a_\ell(v)=O_{p,F,m}(n^{-k(m+1)})
$$
by \Cref{lem:sparse-coordinate-fourier}. If $W=\{1\}$, all the nonrobust tuples are exceptional lifts and $a_\ell(v)=1$. The same argument then bounds their contribution by $e^{-\Omega(n)}$.

\medskip
\noindent\emph{Step 3. From surjection moments to tail probabilities.} For each $1\le k\le d$, there are at most $|G|^k$ choices of ordered bases of $k$-dimensional subspaces of $\widehat G$. By the estimate in the former step, the total contribution from first nonrobust surjections with $\dim_{\F_p}W=k$ is therefore $O_{p,F,m}(|G|^kn^{-k(m+1)})$. For $k=0$, the contribution is at most $n|G|\exp(-\eta^2n/2+o(n))\le e^{-\eta^2n/4}$ for sufficiently large $n$. Summing over all possible dimensions of $W$, we conclude that the expected number of first nonrobust surjections onto $G=G_j$ is at most
$$
O_{p,F,m}\left(e^{-\eta^2n/4}+\sum_{k=1}^d |G|^k n^{-k(m+1)}\right).
$$ The condition of being first nonrobust is invariant under composition with a module automorphism of $G_j$, since such an automorphism permutes the characters of $G_j$ and induces an automorphism of $G_{j-1}$. The action of $\Aut_{\F_p[x]}(G_j)$ on surjections is free and $|\Aut_{\F_p[x]}(G_j)|=|G_j|(1-q^{-1})$. Dividing the preceding bound by this cardinality and using $|G_j|\le n^{m+1/2}$ gives
\begin{equation}\label{eq:first-nonrobust-probability}
\P(\text{there exists a first nonrobust surjection onto }G_j)=O_{p,F,m}(n^{-m-1}).
\end{equation}
Similarly, the expected number of robust surjections onto $G_j$ is at most $1+o(1)$, and the existence of one such surjection implies the existence of at least $q^j(1-q^{-1})$ of them. Thus the probability that a robust surjection exists is $O_q(q^{-j})$. If a nonrobust surjection onto $G_j$ exists, it has a first nonrobust quotient among $G_1,\ldots,G_j$, since $G_0$ is trivially robust. By \eqref{eq:first-nonrobust-probability} and a union bound, the probability of this event is $O_{p,F,m}(jn^{-m-1})$. Combining the probability bounds for the existence of robust and nonrobust surjections, we obtain
$$
\P(\lambda_1\ge j)=O_q(q^{-j})+O_{p,F,m}(jn^{-m-1}).
$$
Since this estimate holds uniformly over the choices of $b_{i\ell}$ and $u_{i\ell}$ in the two-point reduction, averaging over these choices gives the desired bound for arbitrary $\alpha_n$-balanced entry distributions.
\end{proof}

\begin{prop}[Moment tightness for distinguished degrees]\label[proposition]{prop:matrix-moments}
Let $A_n\in\Mat_n(\Z_p)$ have independent $\alpha_n$-balanced entries. Suppose that $n\alpha_n\ge(m+2)\log n$ for sufficiently large $n$. Then for every fixed finite set $S\subseteq\Z_{>0}$,
$$
\sup_{n\ge1}\E[(\deg P_{A_n}^S)^{m+1/8}]<\infty.
$$
\end{prop}
\begin{proof}
Fix $i\in S$, put $q=p^{d_i}$, and write $\lambda=\lambda^{(i)}$. Let $J_n=\lfloor(m+1/2)\log n/\log q\rfloor$. Put $a=m+1/4$. By the tail-sum formula for moments and the fact that $\lambda_1\le n$, we have
$$
\E[\lambda_1^a]=\sum_{j=1}^n(j^a-(j-1)^a)\P(\lambda_1\ge j)
=O_m\left(\sum_{j=1}^n j^{a-1}\P(\lambda_1\ge j)\right).
$$
Since the tail estimate in \Cref{prop:primary-tail} is available only for $j\le J_n$, we split the sum at $J_n$. By monotonicity of the tail probabilities and \Cref{prop:primary-tail}, we obtain
\begin{align*}
\begin{split}
\E[\lambda_1^a]
&=O_m\left(\sum_{j=1}^{J_n}j^{a-1}\P(\lambda_1\ge j)+n^a\P(\lambda_1\ge J_n)\right)\\
&=O_{p,F_i,m}\left(\sum_{j=1}^{J_n}j^{a-1}q^{-j}+n^{-m-1}\sum_{j=1}^{J_n}j^a+n^aq^{-J_n}+n^{a-m-1}J_n\right)\\
&=O_{p,F_i,m}\left(1+n^{-m-1}(\log n)^{a+1}+n^{-1/4}+n^{-3/4}\log n\right)\\
&=O_{p,F_i,m}(1),
\end{split}
\end{align*}
where we used $J_n=O_{q,m}(\log n)$ and $q^{-J_n}=O_q(n^{-m-1/2})$ in the penultimate equality.

For the number of parts $\ell(\lambda)$, the number of surjections onto the simple target $\F_p[x]/(F_i)$ is exactly $q^{\ell(\lambda)}-1$. By \Cref{prop:fixed-target}, the expectation of this number is uniformly bounded, hence $\P(\ell(\lambda)\ge j)=O_{p,F_i,m}(q^{-j})$ for all $j\ge1$. In particular, $\ell(\lambda)$ has uniformly bounded moments of all fixed orders. As $|\lambda|\le\lambda_1\ell(\lambda)$, for $r=m+1/8<a$, H\"older's inequality gives
$$
\E[|\lambda|^r]\le\E[\lambda_1^r\ell(\lambda)^r]\le\E[\lambda_1^a]^{r/a}\E[\ell(\lambda)^{ra/(a-r)}]^{1-r/a}=O_{p,F_i,m}(1).
$$
The result follows from \eqref{eq:matrix-degree} and finiteness of $S$.
\end{proof}

\begin{proof}[Proof of \Cref{thm:matrix-expectation}]
Assume $n\alpha_n\ge(m+2)\log n$ for sufficiently large $n$. Fix $K_1,\ldots,K_m$ and $U$ as in the theorem, and choose $S\subseteq\Z_{>0}$ as in \Cref{subsec:resultant-method}. By \Cref{prop:matrix-moments}, the sequence $(\deg P_{A_n}^S)^m$ is uniformly integrable. By \Cref{prop:matrix-distinguished-limit}, $P_{A_n}^S$ converges weakly to $Q_\infty^{\mathrm{Haar},S}$. Applying the third part of \Cref{thm:resultant-method} and using \eqref{eq:root-count-distinguished} gives convergence of expectations to $\E[Z_U(Q_\infty^{\mathrm{Haar},S})]$, which equals the stated integral by \Cref{prop:haar-limits} and \Cref{thm:haar-correlation}.
\end{proof}

\section{The random polynomial setting}\label{sec:polynomial}

In this section, we prove \Cref{thm:poly-weak,thm:poly-expectation} and establish the sharpness of both sparsity thresholds. In this random polynomial setting, Fourier analysis can be applied directly to the distribution of $P_n$ in quotient rings, without resorting to the surjection moment method.

\subsection{Weak convergence}\label{subsec:poly-weak}
We now prove the corresponding results for polynomials with independent coefficients. In this setting the quotient by a fixed test polynomial is a sum of independent random vectors. Since all the roots under consideration are units, multiplication by $x$ is invertible in the quotient ring. This observation allows us to divide the coefficient indices into consecutive blocks, each of which gives a basis of the quotient.

\begin{lemma}[Fixed polynomial quotients]\label[lemma]{lem:poly-quotient}
Let $P_n$ have independent $\alpha_n$-balanced coefficients in $\Z_p$. Let $Z\in\Z_p[x]$ be a fixed monic polynomial of degree $d\ge 1$ with $Z(0)\in\Z_p^\times$, and fix $k\ge 1$. Under $n\alpha_n\to\infty$, the distribution of $P_n$ in $(\Z/p^k\Z)[x]/(Z)$ converges to the uniform distribution.
\end{lemma}
\begin{proof}
Write $R=(\Z/p^k\Z)[x]/(Z)$. The images of $1,x,\ldots,x^{d-1}$ form a basis over $\Z/p^k\Z$, and $x$ is invertible in $R$ because $Z(0)$ is a unit. Thus, for every $j\ge 0$, the images of $x^j,\ldots,x^{j+d-1}$ also form a basis. For a nontrivial additive character $\chi$ of $R$, at least one element of each consecutive block of length $d$ has nontrivial character value. By independence,
$$
\left|\E[\chi(P_n)]\right|=\prod_{j=0}^n\left|\E[\chi(\xi_{n,j}x^j)]\right|.
$$
For each index $j$ with $\chi(x^j)\ne1$, the map $a\mapsto\chi(ax^j)$ is a nontrivial additive character of $\Z/p^k\Z$. By \Cref{lem:character-damping}, each full block of length $d$ therefore contributes at least one Fourier factor bounded by $\exp(-\alpha_n/p^{2k})$. Hence
$$
|\E[\chi(P_n)]|\le\exp\left(-\frac{\alpha_n}{p^{2k}}\left\lfloor\frac{n+1}{d}\right\rfloor\right)=o(1)
$$
under $n\alpha_n\to\infty$. Fourier inversion on the finite additive group of $R$ proves the lemma.
\end{proof}

\begin{prop}\label[prop]{prop:poly-distinguished-limit}
Suppose that $P_n$ has independent $\alpha_n$-balanced coefficients in $\Z_p$ and that $n\alpha_n\to\infty$. For every finite set $S\subseteq\Z_{>0}\setminus\{1\}$, we have
$$
P_n^S\overset{d}{\longrightarrow}P_\infty^{\mathrm{Haar},S},
$$
where $P_\infty^{\mathrm{Haar},S}$ is the random polynomial in \Cref{prop:haar-limits}.
\end{prop}
\begin{proof}
Recall the convention $P_n^S=1$ on $\overline P_n=0$. By independence,
\begin{equation}\label{eq:zero-poly-reduction}
\P(\overline P_n=0)\le (1-\alpha_n)^{n+1}\le\exp(-(n+1)\alpha_n)=o(1).
\end{equation}
Fix a nonconstant $Z\in\mathscr P^S$. Since $1\notin S$, we have $Z(0)\in\Z_p^\times$. By \eqref{eq:resultant-multiplication}, the reduction of $\Res(Z,P_n)$ modulo $p^k$ is determined by the image of $P_n$ in $(\Z/p^k\Z)[x]/(Z)$. By \Cref{lem:poly-quotient}, for every fixed $k\ge1$, this image converges to the uniform distribution, which is exactly the distribution of the corresponding Haar polynomial image for $n\ge\deg Z-1$. Hence $\val(\Res(Z,P_n))$ converges in distribution to the corresponding Haar limiting resultant valuation, since the events $\{\val\ge k\}$ are determined by reduction modulo $p^k$. On $\overline P_n\ne0$, we have by \eqref{eq:resultant-distinguished} and the symmetry of the resultant valuation
$$
\val(\Res(P_n^S,Z))=\val(\Res(Z,P_n)).
$$
The exceptional event has probability $o(1)$ by \eqref{eq:zero-poly-reduction}. The same holds for the Haar model, so by \Cref{prop:haar-limits} the limiting distribution is that of $\val(\Res(P_\infty^{\mathrm{Haar},S},Z))$. The case $Z=1$ is immediate.

It remains to check degree tightness. Fix $i\in S$ and $r\ge1$. Applying \Cref{lem:poly-quotient} with a monic lift of $F_i^r$ and $k=1$, we have
$$
\lim_{n\to\infty}\P(F_i^r\mid\overline P_n)=p^{-rd_i},
$$
where divisibility includes the zero polynomial. On $\overline P_n\ne0$, \linebreak[3]we have $\deg P_n^S=\allowbreak\sum_{i\in S}d_i\ord_{F_i}(\overline P_n)$ by \eqref{eq:distinguished-degree}. In particular, for $r\ge1$,
$$
\limsup_{n\to\infty}\P\left(\deg P_n^S>(r-1)\sum_{i\in S}d_i\right)\le\sum_{i\in S}p^{-rd_i}.
$$
Letting $r\to\infty$ proves degree tightness (the finitely many initial $n$ do not affect tightness). By the first two parts of \Cref{thm:resultant-method}, this completes the proof.
\end{proof}

\begin{proof}[Proof of \Cref{thm:poly-weak}]
Assume $n\alpha_n\to\infty$. For $K_1,\ldots,K_m$ and $U$ as in the theorem, choose a finite set $S\subseteq\Z_{>0}\setminus\{1\}$ such that $\mathcal O_{K_j}^{\times,\mathrm{new}}\subseteq\bigcup_{i\in S}\mathcal U_i$ for each $j$. By \Cref{prop:poly-distinguished-limit,prop:haar-limits}, $P_n^S$ converges weakly to $P_\infty^{\mathrm{Haar},S}$, which is almost surely squarefree. By the third part of \Cref{thm:resultant-method},
$$
Z_U(P_n^S)\overset{d}{\longrightarrow}Z_U(P_\infty^{\mathrm{Haar},S})\overset{d}{=}Z_U^{\mathrm{Haar},\mathrm{poly}}.
$$
By \eqref{eq:root-count-distinguished}, the probability that $Z_U(P_n)$ differs from $Z_U(P_n^S)$ is at most $\P(\overline P_n=0)=o(1)$. This gives the desired weak convergence. 
\end{proof}

\subsection{Convergence of expectations}\label{subsec:poly-expectation}
In contrast to ordinary tightness, moment tightness requires controlling divisibility by polynomials of growing degree. For our purpose, it suffices to consider polynomials of degree at most $2(\log n)^2$. We use the block structure from \Cref{lem:poly-quotient} and average the Fourier factors to retain the coefficient $1$ in the exponential decay in the critical regime.

\begin{prop}[Uniform divisibility bound]\label[prop]{prop:poly-divisibility}
Suppose that $P_n$ has independent $\alpha_n$-balanced coefficients in $\Z_p$ and that $n\alpha_n\le(m+1)\log n$ for some fixed $m\ge1$. Let $Z\in\F_p[x]$ be monic of degree $1\le d\le 2(\log n)^2$ with $Z(0)\ne0$. Then, for all sufficiently large $n$,
\begin{equation}\label{eq:poly-coarse}
\P(Z\mid\overline P_n)\le\exp(-c_p\min\{d,n\alpha_n\})
\end{equation}
for some constant $c_p>0$ depending only on $p$. Moreover, if $(\log n)^2\le d\le 2(\log n)^2$, then uniformly over such $Z$,
\begin{equation}\label{eq:poly-fine}
\P(Z\mid\overline P_n)=O_{p,m}(e^{-n\alpha_n}).
\end{equation}
\end{prop}
\begin{proof}
Put $R=\F_p[x]/(Z)$ and $\zeta=\exp(2\pi i/p)$. Since $\alpha_n\le 1/2$ for sufficiently large $n$, by \Cref{lem:two-point} we may reduce to the case in which $\xi_{n,j}\bmod p=b_j+u_jX_j$ with $u_j\in\F_p^\times$ and independent Bernoulli$(\alpha_n)$ variables $X_j$. Fourier inversion on the additive group of $R$ gives
$$
\P(Z\mid\overline P_n)\le p^{-d}\sum_{\chi\in\widehat R}\prod_{j=0}^n c_{\alpha_n}(\chi(u_jx^j)).
$$
Divide the indices into $\lfloor(n+1)/d\rfloor$ full blocks of length $d$ and discard the factors in the final incomplete block, if any, as they are at most one. Since $Z(0)\ne0$, the vectors $u_jx^j$ in each block form an $\F_p$-basis of $R$. Thus, for uniform $\chi\in\widehat R$, their character values are independent and uniform among the $p$-th roots of unity. By H\"older's inequality, with all exponents equal to $\lfloor(n+1)/d\rfloor$, we have
\begin{equation}\label{eq:poly-holder}
\begin{split}
\P(Z\mid\overline P_n)&\le\prod_{b=0}^{\lfloor(n+1)/d\rfloor-1}\left(p^{-d}\sum_{\chi\in\widehat R}\prod_{j=bd}^{(b+1)d-1}c_{\alpha_n}(\chi(u_jx^j))^{\lfloor(n+1)/d\rfloor}\right)^{1/\lfloor(n+1)/d\rfloor}\\
&=\left(\frac1p\sum_{a\in\F_p}c_{\alpha_n}(\zeta^a)^{\lfloor(n+1)/d\rfloor}\right)^d.
\end{split}
\end{equation}
By \Cref{lem:character-damping}, for $a\ne0$ we have $c_{\alpha_n}(\zeta^a)\le e^{-\alpha_n/p^2}$, so
\begin{align*}
\begin{split}
\frac1p\sum_{a\in\F_p}c_{\alpha_n}(\zeta^a)^{\lfloor(n+1)/d\rfloor}&\le\frac{1+(p-1)e^{-\alpha_n\lfloor(n+1)/d\rfloor/p^2}}p\\
&\le\exp(-c_p\min\{\alpha_n\lfloor(n+1)/d\rfloor,1\})
\end{split}
\end{align*}
for a constant $c_p>0$ depending only on $p$. Since $d\lfloor(n+1)/d\rfloor\ge n/2$ for sufficiently large $n$, this gives \eqref{eq:poly-coarse} by \eqref{eq:poly-holder} after decreasing the constant.

Now suppose that $(\log n)^2\le d\le 2(\log n)^2$. Then $\alpha_n\lfloor(n+1)/d\rfloor=O_m((\log n)^{-1})$. By \eqref{eq:fourier-expansion}, uniformly over $a\in\F_p$,
$$
c_{\alpha_n}(\zeta^a)^{\lfloor(n+1)/d\rfloor}=1-\alpha_n\left\lfloor\frac{n+1}{d}\right\rfloor(1-\Re\zeta^a)+O\left(\frac{n^2\alpha_n^2}{d^2}\right).
$$
By \eqref{eq:character-orthogonality}, $p^{-1}\sum_{a\in\F_p}(1-\Re\zeta^a)=1$. Since $d\lfloor(n+1)/d\rfloor=n+O(d)$, we have
\begin{align*}
\begin{split}
d\log\left(\frac1p\sum_{a\in\F_p}c_{\alpha_n}(\zeta^a)^{\lfloor(n+1)/d\rfloor}\right)&=-d\alpha_n\left\lfloor\frac{n+1}{d}\right\rfloor+O\left(\frac{n^2\alpha_n^2}{d}\right)\\
&=-n\alpha_n+O\left(d\alpha_n+\frac{n^2\alpha_n^2}{d}\right)\\
&=-n\alpha_n+O_m(1).
\end{split}
\end{align*}
The last estimate follows from $n\alpha_n\le(m+1)\log n$ and $(\log n)^2\le d\le 2(\log n)^2$. Combining this with \eqref{eq:poly-holder} proves \eqref{eq:poly-fine}.
\end{proof}

\begin{prop}[Moment tightness for polynomial degrees]\label[prop]{prop:poly-moments}
Let $P_n$ have independent $\alpha_n$-balanced coefficients in $\Z_p$. Fix $m\ge1$ and a finite set $S\subseteq\Z_{>0}\setminus\{1\}$. Under $n\alpha_n-m\log n\to+\infty$, the sequence $(\deg P_n^S)^m$ is uniformly integrable. Moreover,
$$
n^m\P(\overline P_n=0)\longrightarrow0.
$$
\end{prop}
\begin{proof}
By decreasing the balance parameter to $\min\{\alpha_n,(m+1)\log n/n\}$ for sufficiently large $n$, we may assume that $n\alpha_n\le(m+1)\log n$ while preserving $n\alpha_n-m\log n\to+\infty$. By independence,
$$
n^m\P(\overline P_n=0)\le\exp(m\log n-(n+1)\alpha_n)=o(1).
$$
Fix $i\in S$. On $\overline P_n\ne0$, we have $d_i\ord_{F_i}(\overline P_n)\le n$ and $\deg P_n^S=\sum_{i\in S}d_i\ord_{F_i}(\overline P_n)$ by \eqref{eq:distinguished-degree}, whereas $\deg P_n^S=0$ on $\overline P_n=0$. Since $S$ is fixed and finite, it suffices to show that the contribution to the $m$th moment of each summand from large values of $\ord_{F_i}(\overline P_n)$ tends to zero. In the following, expectations involving $\ord_{F_i}(\overline P_n)$ are restricted to $\overline P_n\ne0$, with the integrand taken to be zero on the complementary event.

Since $F_i(0)\ne0$, applying \eqref{eq:poly-coarse} in \Cref{prop:poly-divisibility} to $Z=F_i^r$ gives, for $1\le d_i r\le 2(\log n)^2$,
\begin{equation}\label{eq:poly-multiplicity-coarse}
\P(\overline P_n\ne0,\ d_i\ord_{F_i}(\overline P_n)\ge d_i r)\le\exp(-c_p\min\{d_i r,n\alpha_n\}).
\end{equation}
Applying the refined estimate \eqref{eq:poly-fine} to $Z=F_i^{\lceil(\log n)^2/d_i\rceil}$, whose degree lies between $(\log n)^2$ and $2(\log n)^2$ for sufficiently large $n$, gives
\begin{equation}\label{eq:poly-multiplicity-fine}
\P(\overline P_n\ne0,\ d_i\ord_{F_i}(\overline P_n)\ge(\log n)^2)=O_{p,m}(e^{-n\alpha_n}).
\end{equation}
In particular, by \eqref{eq:poly-multiplicity-fine},
$$
\E\left[(d_i\ord_{F_i}(\overline P_n))^m\mathbf 1_{\{d_i\ord_{F_i}(\overline P_n)\ge(\log n)^2\}}\right]=O_{p,m}(n^me^{-n\alpha_n})=o(1).
$$
For the intermediate range $n\alpha_n<d_i\ord_{F_i}(\overline P_n)<(\log n)^2$, applying \eqref{eq:poly-multiplicity-coarse} at $r=\lfloor n\alpha_n/d_i\rfloor+1$ gives
$$
\E\left[(d_i\ord_{F_i}(\overline P_n))^m\mathbf 1_{\{n\alpha_n<d_i\ord_{F_i}(\overline P_n)<(\log n)^2\}}\right]
\le(\log n)^{2m}\exp(-c_p n\alpha_n)=o(1),
$$
since $n\alpha_n\ge m\log n$ for sufficiently large $n$. Finally, by \eqref{eq:poly-multiplicity-coarse}, for any $D\ge1$,
$$
\E\left[(d_i\ord_{F_i}(\overline P_n))^m\mathbf 1_{\{D<d_i\ord_{F_i}(\overline P_n)\le n\alpha_n\}}\right]\le\sum_{r>D/d_i}(d_i r)^m\exp(-c_p d_i r).
$$
Combining the three ranges and letting $D\to\infty$, we obtain
$$
\lim_{D\to\infty}\limsup_{n\to\infty}\E\left[(d_i\ord_{F_i}(\overline P_n))^m\mathbf 1_{\{d_i\ord_{F_i}(\overline P_n)>D\}}\right]=0.
$$
This completes the proof.
\end{proof}

\begin{proof}[Proof of \Cref{thm:poly-expectation}]
Assume $n\alpha_n-m\log n\to+\infty$. Fix $K_1,\ldots,K_m,U$ and choose a finite set $S\subseteq\Z_{>0}\setminus\{1\}$ as in \Cref{subsec:resultant-method}. By \Cref{prop:poly-distinguished-limit}, $P_n^S\overset{d}{\longrightarrow}P_\infty^{\mathrm{Haar},S}$. By \Cref{prop:poly-moments}, the sequence $(\deg P_n^S)^m$ is uniformly integrable. Hence the third part of \Cref{thm:resultant-method} gives
$$
\lim_{n\to\infty}\E[Z_U(P_n^S)]=\E[Z_U(P_\infty^{\mathrm{Haar},S})].
$$
By \eqref{eq:root-count-distinguished} and the convention for $P_n^S$ on $\overline P_n=0$, we have
$$
|\E[Z_U(P_n)]-\E[Z_U(P_n^S)]|\le n^m\P(\overline P_n=0)=o(1),
$$
where the last equality follows from \Cref{prop:poly-moments}. By the Haar polynomial correlation formula of Caruso \cite[Theorem~5.8]{caruso} recalled in \Cref{subsec:haar-correlations}, and by \Cref{prop:haar-limits}, the limiting expectation is the claimed integral. 
\end{proof}

We finish by providing an example that shows the optimality assertions in \Cref{thm:poly-weak,thm:poly-expectation}. The following construction illustrates why the two thresholds differ in the polynomial setting.
\begin{example}[Rare polynomials with many unit roots]\label[example]{ex:poly}
For each $n$, take the $n$ distinct units $1,p+1,\ldots,(n-1)p+1$ and write
$$
B_n(x)=\prod_{i=0}^{n-1}(x-ip-1)=\sum_{j=0}^n b_{n,j}x^j.
$$
Let $P_n(x)=\sum_{j=0}^n(b_{n,j}+X_{n,j})x^j$, where the $X_{n,j}$ are independent Bernoulli$(\alpha_n)$ variables. For $\alpha_n\le 1/2$, the coefficients of $P_n$ are independent and $\alpha_n$-balanced. On the event $E_n=\{X_{n,0}=\cdots=X_{n,n}=0\}$, the polynomial $P_n$ is equal to $B_n$, and hence has $n$ distinct rational unit roots. In particular, for $K_i=\Q_p$ for all $i$ and $U=(\Z_p^\times)^m$, we have $Z_U(P_n)=(n)_m$ on $E_n$, where $(n)_m=n(n-1)\cdots(n-m+1)$ for $n\ge m$, and $\P(E_n)=(1-\alpha_n)^{n+1}$.

Suppose first that $n\alpha_n$ does not tend to infinity. Passing to a subsequence on which $n\alpha_n$ is bounded, we have $\liminf\P(E_n)>0$. Since $(n)_m\to\infty$, the root counts are not tight along that subsequence, proving the necessity of the condition $n\alpha_n\to\infty$.

For the convergence of expectations, suppose that $n\alpha_n=m\log n+c+o(1)$ for some $c\in\R$. Then
\begin{equation}\label{eq:poly-endpoint}
\E[Z_U(P_n)\mathbf 1_{E_n}]=(n)_m(1-\alpha_n)^{n+1}=e^{-c}+o(1).
\end{equation}
This contribution must be added to, rather than compared directly with, the Haar limiting expectation. To see this, fix an integer $D\ge 1$. We have
$$
\E[Z_U(P_n)]\ge\E[\min\{Z_U(P_n),D\}]+\big((n)_m-D\big)\P(E_n)
$$
for all $n$ with $(n)_m\ge D$. Since $n\alpha_n\to\infty$, \Cref{thm:poly-weak} implies convergence of the first term to $\E[\min\{Z_U^{\mathrm{Haar},\mathrm{poly}},D\}]$. Taking the lower limit, using \eqref{eq:poly-endpoint}, and then letting $D\to\infty$, we obtain
$$
\liminf_{n\to\infty}\E[Z_U(P_n)]\ge\E[Z_U^{\mathrm{Haar},\mathrm{poly}}]+e^{-c}.
$$
More generally, if $n\alpha_n-m\log n$ fails to tend to $+\infty$, pass to a subsequence on which it is bounded above. If $n\alpha_n$ remains bounded along a further subsequence, the no-perturbation event makes the expectation diverge. Otherwise we may pass to a further subsequence with $n\alpha_n\to\infty$. On that subsequence $n\alpha_n=O(\log n)$, and the expansion
$$
(n)_m(1-\alpha_n)^{n+1}=\exp(m\log n-n\alpha_n+o(1))
$$
gives a positive lower bound on the excess contribution, by the same truncation argument. Thus expectation universality fails whenever $n\alpha_n-m\log n$ fails to tend to $+\infty$, in the stated uniform sense. 
\end{example}

\bibliographystyle{amsplain}
\bibliography{references}

@incollection{ibragimovZaporozhets,
  author = {Ibragimov, Ildar and Zaporozhets, Dmitry},
  title = {On distribution of zeros of random polynomials in complex plane},
  booktitle = {Prokhorov and Contemporary Probability Theory},
  pages = {303--323},
  publisher = {Springer},
  year = {2013},
  eprint = {1102.3517},
  archivePrefix = {arXiv}
}

@article{dauvergne,
  author = {Dauvergne, Duncan},
  title = {A necessary and sufficient condition for convergence of the zeros of random polynomials},
  journal = {Advances in Mathematics},
  volume = {384},
  pages = {107691},
  year = {2021}
}

@article{taoVuPolynomial,
  author = {Tao, Terence and Vu, Van},
  title = {Local universality of zeroes of random polynomials},
  journal = {International Mathematics Research Notices},
  volume = {2015},
  number = {13},
  pages = {5053--5139},
  year = {2015}
}

@article{taoVuUniversality,
  author = {Tao, Terence and Vu, Van},
  title = {Random matrices: Universality of local eigenvalue statistics},
  journal = {Acta Mathematica},
  volume = {206},
  pages = {127--204},
  year = {2011}
}

@article{erdosYauUniversality,
  author = {Erd{\H{o}}s, L{\'a}szl{\'o} and Yau, Horng-Tzer},
  title = {Universality of local spectral statistics of random matrices},
  journal = {Bulletin of the American Mathematical Society},
  volume = {49},
  pages = {377--414},
  year = {2012}
}

@article{huangLandonYau,
  author = {Huang, Jiaoyang and Landon, Benjamin and Yau, Horng-Tzer},
  title = {Bulk universality of sparse random matrices},
  journal = {Journal of Mathematical Physics},
  volume = {56},
  number = {12},
  pages = {123301},
  year = {2015}
}

@article{rudelsonTikhomirov,
  author = {Rudelson, Mark and Tikhomirov, Konstantin},
  title = {The sparse circular law under minimal assumptions},
  journal = {Geometric and Functional Analysis},
  volume = {29},
  pages = {561--637},
  year = {2019}
}

@article{basakRudelson,
  author = {Basak, Anirban and Rudelson, Mark},
  title = {Sharp transition of the invertibility of the adjacency matrices of sparse random graphs},
  journal = {Probability Theory and Related Fields},
  volume = {180},
  pages = {233--308},
  year = {2021}
}

@article{woodCL,
  author = {Wood, Melanie Matchett},
  title = {Random integral matrices and the {Cohen-Lenstra} heuristics},
  journal = {American Journal of Mathematics},
  volume = {141},
  number = {2},
  pages = {383--398},
  year = {2019}
}

@misc{resultant,
  author = {Shen, Jiahe},
  title = {The resultant distribution method: universality for {$p$}-adic random matrices and polynomials},
  journal = {arXiv preprint},
  year = {2026},
  note = {\href{https://arxiv.org/abs/2608.06576v2}{arXiv:2608.06576v2}}
}

@misc{rational,
  author = {Shen, Jiahe},
  title = {Sharp threshold for universality of rational canonical forms over a finite field},
  journal = {arXiv preprint},
  year = {2026},
  note = {\href{https://arxiv.org/abs/2609.01413v2}{arXiv:2609.01413v2}}
}

@misc{cheongYu,
  author = {Cheong, Gilyoung and Yu, Myungjun},
  title = {The distribution of the cokernel of a polynomial evaluated at a random integral matrix},
  journal = {arXiv preprint},
  year = {2023},
  note = {\href{https://arxiv.org/abs/2303.09125v3}{arXiv:2303.09125v3}}
}

@misc{sawinWood,
  author = {Sawin, Will and Wood, Melanie Matchett},
  title = {The moment problem for random objects in a category},
  journal = {arXiv preprint},
  year = {2022},
  note = {\href{https://arxiv.org/abs/2210.06279}{arXiv:2210.06279}}
}

@misc{shenVanPeski,
  author = {Shen, Jiahe and Van Peski, Roger},
  title = {Eigenvalues of {$p$}-adic random matrices},
  journal = {arXiv preprint},
  year = {2026},
  note = {\href{https://arxiv.org/abs/2601.06283}{arXiv:2601.06283}}
}

@article{caruso,
  author = {Caruso, Xavier},
  title = {Where are the zeroes of a random {$p$}-adic polynomial?},
  journal = {Forum of Mathematics, Sigma},
  year = {2022},
  volume = {10},
  pages = {e55},
  note = {\href{https://arxiv.org/abs/2110.03942}{arXiv:2110.03942}}
}

@article{lee,
  author = {Lee, Jungin},
  title = {Sharp threshold for universality of cokernels of random matrices over finite fields},
  journal = {Proceedings of the London Mathematical Society},
  year = {2026},
  volume = {133},
  number = {4},
  pages = {e70227}
}
\end{document}